\documentclass{amsart}
\usepackage{hyperref}
\usepackage{cleveref}
\usepackage{graphicx}
\usepackage{color}
\usepackage{bm}
\usepackage{amsfonts}
\usepackage{mathtools}
\usepackage{xcolor}
\usepackage{amssymb}
\usepackage{mathrsfs}
\usepackage{url}
\usepackage{makecell}
\usepackage{multirow}

\def\mF{\mathcal{F}}

\def\bbC{\mathbb{C}}

\newcommand{\be}{\begin{equation}}
\newcommand{\ee}{\end{equation}}
\newcommand{\beq}{\begin{equation}}
\newcommand{\eeq}{\end{equation}}
\newcommand{\baray}{\begin{array}}
\newcommand{\earay}{\end{array}}

\newcommand{\bbm}{\begin{bmatrix}}
\newcommand{\ebm}{\end{bmatrix}}
\newcommand{\bpm}{\begin{pmatrix}}
\newcommand{\epm}{\end{pmatrix}}

\newcommand{\bC}{\mathbb{C}}

\newcommand{\cF}{\mathcal{F}}
\newcommand{\cpx}{\mathbb{C}}
\newcommand{\lmd}{\lambda}

\newcommand{\reff}[1]{(\ref{#1})}
\newcommand{\mc}[1]{\mathcal{#1}}

\newcommand{\sig}{\sigma}

\newcommand{\nn}{\nonumber}

\newcommand{\tspan}{\text{span}}

\newcommand{\rank}{\text{rank}}
\newcommand{\diag}{\text{diag}}

\renewcommand{\tilde}{\widetilde}
\renewcommand{\hat}{\widehat}

\input epsf

\newtheorem{theorem}{Theorem}[section]

\newtheorem{alg}[theorem]{Algorithm}
\newtheorem{example}[theorem]{Example}

\newtheorem{definition}{Definition}[section]
\newtheorem{lemma}[theorem]{Lemma}

\numberwithin{equation}{section}

\begin{document}

\title[Generating Polynomials and Tensor Decompositions]
{Nonsymmetric Tensor Decompositions with Dimensional Ranks}

\author[Jiawang~Nie]{Jiawang Nie}
\address{Jiawang Nie,  Department of Mathematics,
University of California San Diego,
9500 Gilman Drive, La Jolla, CA, USA, 92093.}
\email{njw@math.ucsd.edu}

\author[Zi~Yang]{Zi Yang}
\address{Zi Yang, Department of Mathematics and Statistics,
University at Albany SUNY,
1400 Washington Ave, Albany, NY, USA, 12222.}
\email{zyang8@albany.edu}

\author[Hongchao Zhang]{Hongchao Zhang}
\address{Hongchao Zhang and Zequn Zheng, Department of Mathematics,
Louisiana State University, Baton Rouge, LA 70803-4918.}
\email{hozhang@math.lsu.edu,zzheng@lsu.edu}

\author[Zequn Zheng]{Zequn Zheng}

\begin{abstract}
This paper studies how to compute tensor decompositions for cubic order tensors in
$\mathbb{C}^{n_1 \times n_2 \times n_3}$ with $n_1 \ge n_2 \ge n_3$.
We consider tensors whose ranks do not exceed the largest dimension $n_1$.
Such tensors are said to have dimensional ranks.
A numerical algorithm based on generating polynomials and matrices
is proposed to compute tensor decompositions.
For generic tensors of the rank
$
r \leq \min \{n_1,  \frac{1}{2} n_2n_3 \},
$
we show that their rank decompositions can be computed by this algorithm that only requires to solve linear equations and eigenvalue decompositions.
That is, for generic tensors of ranks in this range, their rank decompositions
can be obtained by standard routines in numerical linear algebra.
Numerical experiments are provided to demonstrate the efficiency of this method.
\end{abstract}


%
%

\maketitle

\section{Introduction}

Let $\mathbb{C}^{n_1\times \cdots \times n_m}$ be the space of order-$m$
tensors with dimension $(n_1,\ldots,n_m)$ and over the complex field $\cpx$.
A tensor $\cF \in \mathbb{C}^{n_1\times \cdots \times n_m}$
can be viewed as the multi-dimensional array such that
\begin{equation*}
\cF \, = \, (\cF_{i_1 \ldots i_m})_{1\le i_1\le n_1,\ldots,1\le i_m \le n_m}.
\end{equation*}
For vectors ${u}_i \in \mathbb{C}^{n_i}$, $i=1,\ldots,m$, the outer product
${u}_1 \otimes \cdots \otimes {u}_m$ is the tensor such that
$
({u}_1 \otimes \cdots \otimes {u}_m)_{i_1 \ldots i_m}  =
({u}_1)_{i_1} \cdots ({u}_m)_{i_m}.
$
{Nonzero} tensors of the form ${u}_1 \otimes \cdots \otimes {u}_m$
are rank-$1$ tensors. Every tensor $\cF$ can be written as
\be  \label{sum_pure}
    \cF = \sum_{i=1}^r {u}^{i,1}\otimes \cdots \otimes {u}^{i,m},
\ee
for vectors ${u}^{i,j} \in \bC^{n_j} $. The smallest $r$ such that \reff{sum_pure} holds
is called the rank of $\cF$, for which we denote $\rank(\cF)$.
We refer to \cite{hitchcock1928,Land12,Lim13} for introductions to tensor ranks.
The equation \reff{sum_pure} with the smallest $r$ is called a rank decomposition.
For convenience of writing,
we may also just call it a tensor decomposition.
In the literature, the above decomposition is referenced as
canonical polyadic decomposition
\cite{Domanov_2014,DomLath15,hitchcock1927}.
The tensor $\mF$ is said to have {\it dimensional rank}
if its rank $r$ does not exceed the maximum of $n_1,\ldots, n_m$.
The vectors $u^{i,j}$ in \reff{sum_pure} are called {\it factor} vectors.
Tensor decompositions have broad applications in
quantum information theory
\cite{DFLW17,dressler2022separability,nie2020hermitian}, and
recovery of hidden structures and patterns
\cite{guo2025diagonal,NWZ22}.
More tensor applications can be found in \cite{KoldaBader09}.

There exists extensive work on computing tensor rank decompositions.
The decomposition \reff{sum_pure} can be formulated
as a nonlinear least squares problem. Some methods compute tensor rank decompositions
by solving this nonlinear optimization problem
\cite{BreiVann18,DeLathNion08,SorBarDeLath13,vervliet2015randomized}.
%
%
For high dimensional tensors, computing full gradients or performing complete iteration steps is expensive. To save computational costs for optimization based methods, some work employs stochastic gradient descent and randomization techniques \cite{battaglino2018practical,kolda2020stochastic,
RandomizedAlgorithmsMinster,vervliet2015randomized}.
These optimization methods solve nonconvex optimization problems, so they
often suffer from convergence to stationary points or local minima, {which often prevent to get accurate tensor decompositions.}
Tensors are closely related to polynomial optimization \cite{MPO23}.
Tensor decompositions can also be obtained by solving certain polynomial equations
which are selected from apolarity ideals.
Hankel operators and moment matrices play important roles for doing this
\cite{BBCM13,BerTau20,BCMT10,gp2017,OedOtt13,telen2021normal}.
%
%
Some methods compute tensor decompositions by
solving certain linear systems and generalized eigenvalue problems,
which are basic routines in numerical linear algebra
\cite{Domanov_2014,DomLath15,domanov2017canonical,ALinkBetween,LeuRosAbe93,telen2021normal}.
These methods typically have restrictions about ranks and dimensions.
Their computational expenses can be high if the tensor dimensions and ranks are large.

In computational practice, we often prefer that
the tensor rank decomposition is unique.
A rank-$r$ tensor $\mF$ is said to have a unique rank decomposition {if it is unique up to permutation and scaling of factor vectors. That is, if, in addition to \reff{sum_pure}, $\mF$ has another decomposition
$
\mF = \sum_{i=1}^r  v^{i,1}\otimes\cdots\otimes v^{i,m},
$
then there exist a permutation $\pi$ of $(1, \ldots, r)$ and
nonzero scalars $\lambda_{i,j}$ such that}
\[
v^{i,j}=\lambda_{i,j}u^{\pi(i),j},
\quad
\lambda_{i,1} \cdots \lambda_{i,m}  = 1,
\quad
i=1,\ldots,r,\quad j=1,\ldots,m.
\]
In the literature, when the rank decomposition is unique,
the tensor $\mF$ is also called $r$-identifiable
\cite{ChiOtt2012,ChiOttVan14,ChiOttVan17}.
A classical result about uniqueness for a particular tensor
is the Kruskal type theorem \cite{Kruskal77,SidBro00}.
Let $\sig_r$ denote the set of rank-$r$ tensors in
$\cpx^{n_1 \times \cdots \times n_m}$. We say that a {\it generic} tensor in
$\sig_r$ have unique rank decomposition
if there exists a Zariski dense open subset $U \subseteq \sig_r$
such that every tensor in $U$ has a unique rank decomposition.
We refer to \cite{Bocci2014,ChiOtt2012,ChiOttVan14,ChiOttVan17,
Domanov2013,DomLath15,domanov2017canonical}
for unique rank decompositions of generic tensors {of given ranks.}
%
%

\subsection*{Contributions}

This paper studies how to compute tensor decompositions
for cubic order tensors in $\bC^{n_1\times n_2\times n_3}$.
One can generally assume $n_1\ge n_2\ge n_3$.
We focus on tensors that have dimensional ranks, i.e., their ranks are at most $n_1$.
%
%
We propose a method for computing tensor rank decompositions as in \eqref{sum_pure}.
It is based on generating polynomials.
This approach is shown to be effective for computing
symmetric tensor decompositions and low rank tensor approximations
\cite{gp2017,gp2017LR}.

Consider a tensor $\cF \in \bC^{n_1 \times n_2 \times n_3}$ with rank $r \le n_1$.
Its tensor decomposition can be determined by a $r$-by-$|J|$ matrix $G$,
where $J$ is the set as in \reff{set:J}
and $G$ is the generating matrix satisfying \reff{linear_eq_g}.
Of particular importance is the companion matrix $M^{j,k}[G]$,
defined as in \reff{mjk}. The generating matrix $G$ satisfies equations
\be  \label{AM=B}
A[\mF,j] M^{j,k}[G]^\top \, = \, B[\mF,j,k]
\ee
for all $2\le j\le 3$ and for all $2\le k\le n_j$,
where the matrices $A[\mF,j]$, $B[\mF,j,k]$ are given in \reff{def:A_b}.
Our method consists of three major steps:
\begin{itemize}

\item[I)] Compute matrices $M^{3,k}[G]$, $k=2,\ldots,n_3$,
such that they are simultaneously diagonalizable.

\item[II)] Compute linearly independent common eigenvectors
of the matrices $M^{3,k}[G]$, $k=2,\ldots,n_3$.

\item[III)] Compute the factor vectors $u^{i,j}$ in \reff{sum_pure}
by solving some linear equations given by $\mF$, $G$.

\end{itemize}
The details for the above are given in Algorithm~\ref{alg:order3}.

Steps~II) and III) can be done by standard numerical linear algebra routines
of eigenvalue decompositions and linear system solvers.
The major computational work is in Step~I), to compute $G$ such that
all $M^{3,k}[G]$ are simultaneously diagonalizable.
When the rank $r\le n_2$, the matrix $M^{3,k}[G]$ can be fully determined
by the equation~\eqref{linear_eq},
since $A[\mF,3]$ generically has full column rank.
For this case, there is no additional work for computing $M^{3,k}[G]$,
so the tensor decomposition can be obtained in Steps~II) and III).
This is shown in the recent work \cite{NWZ23}.

However, for the case $n_2 < r \le n_1$,
the linear system \reff{AM=B} is underdetermined,
because $A[\mF,3]$ cannot have full column rank.
Then, getting $G$ such that the matrices $M^{3,k}[G]$
are simultaneously diagonalizable
becomes difficult. To ensure the simultaneous diagonalizability,
we pose the necessary commutative equations
\be \label{commeqn}
M^{3,i}[G] M^{3,j}[G] - M^{3,j}[G]M^{3,i}[G] \, = \, 0
\ee
for all $2 \le i < j \le n_3$.
They are quadratic equations about the generating matrix $G$.
Solving quadratic equations is generally challenging.
However, the commutative equations \reff{commeqn} have special properties.
We can extract additional linear equations about $G$ from \reff{commeqn}.
For generic cases, we show that these additional linear equations
can uniquely determine all matrices $M^{3,k}[G]$ if
$
r  \le  \min \{ n_1,  \frac{1}{2} n_2 n_3  \} .
$
In summary, if the tensor $\mF$ has the rank $r$ as above,
then its rank decomposition can be obtained by this method,
which only requires to solve linear equations and eigenvalue decompositions.

The rest of the paper is organized as follows.
Section~\ref{sc:Preliminary} reviews some backgrounds about tensor decompositions,
including generating polynomials and generating matrices.
Section~\ref{sc:alg} gives the major algorithm for computing tensor decompositions
and proves some basic properties.
Section~\ref{sc:findG} discusses how to obtain
simultaneously diagonalizable matrices $M^{3,k}[G]$.
Section~\ref{ssc:GPprop} proves the full column rank property
of the main linear system in the generic case.
Some numerical experiments are presented in Section~\ref{sc:example}.
Section~\ref{sc:con} draws some conclusions.

\section{Preliminaries}
\label{sc:Preliminary}

\subsection*{Notation}
The symbol $\mathbb{R}$ (resp., $\mathbb{C}$)
denotes the field of real numbers (resp., complex numbers).
For an integer $k>0$, $[k]$ stands for the set $\{ 1, \ldots, k \}$.
Calligraphic letters (e.g., $\mathcal{F}$) represent tensors, with
$\mathcal{F}_{i_1 \ldots i_m}$ denoting the $(i_1,\ldots,i_m)$th entry of $\mathcal{F}$.
The symbol $I_n$ stands for the $n$-by-$n$ identity matrix.
The $e_i$ denotes the $i$th unit canonical vector with proper dimension whose
$i$th entry equals one and all others equal zeros.
Uppercase letters (e.g., $A$) represent matrices,
with $A_{ij}$ denoting the $(i,j)$th entry of matrix $A$.
Lowercase letters (e.g., ${v}$) represent vectors and
${v}_i$ represents the $i$th entry of vector $v$.
For a vector $v$, $\mbox{diag}({v})$ denotes the diagonal matrix
whose diagonal entries are entries of $v$.
The subscript ${v}_{s:t}$ denotes the subvector $(v_s,\ldots,v_t)^\top$ of $v$.
For a matrix $A$, the subscript notation $A_{:,j}$ and $A_{i,:}$
represent its $j$th column and $i$th row, respectively.
A similar subscript notation is used for tensors.
For a complex matrix $A$, $A^\top$ denotes its transpose.
For a set $S$ of vectors, $\tspan\{S\}$ denotes the subspace
spanned by vectors in $S$.
For a vector space $\mathcal{V}$,
its dimension is denoted as $\dim \left(\mathcal{V} \right)$.
For a finite set $T$, $|T|$ denotes its cardinality.

For two matrices $A = (A_{ij}) \in \bC^{m \times n} $
and $B\in \bC^{p \times q}$, their Kronecker product is
\begin{equation*}
A \boxtimes B \, \coloneqq \,
\big( A_{ij} B \big)  \in \bC^{mp \times nq}.
\end{equation*}
For the decomposition of $\cF$ as in \reff{sum_pure},
we denote the factor matrices
\begin{align}
U^{(j)} \, \coloneqq \,
\bbm
{u}^{1,j} & {u}^{2,j} & \cdots & {u}^{r,j}
\ebm, ~~
j =1, \ldots, m.
\end{align}
For convenience of notation, we also denote
\begin{equation*}
U^{(1)} \circ U^{(2)}\circ \cdots \circ U^{(m)}  \, \coloneqq \,
\sum_{i=1}^r
u^{i,1} \otimes u^{i,2} \otimes \cdots \otimes u^{i,m}.
\end{equation*}
Let $\diag(B_1,\cdots,B_n)$ denote the diagonal block matrix
whose diagonal blocks are $B_1$, \ldots, $B_n$ respectively.
For a cubic order tensor $\mF \in \mathbb{C}^{n_1 \times n_2 \times n_3}$
and $k=1,2,3$, its mode-$k$ flattening is the matrix
$\mathrm{Flat}_k(\mF) \in \mathbb{C}^{n_k \times \frac{n_1n_2n_3}{n_k}}$ such that
\[
\Big( \mathrm{Flat}_k(\mF) \Big)_{i_k j}=\mathcal{F}_{i_1 i_2 i_3},
\]
where $i_k \in [n_k]$ and $j \in [n_1n_2n_3/n_k]$ are related as
\[
 j = 1+\sum_{ k \ne l \in [3] }(i_l-1)J_l
 \quad \text{where}\quad  J_l \coloneqq
 \prod_{k \ne p \in [l-1] } n_p .
\]
It is well known that $\rank (\mF) \ge \rank\, \mathrm{Flat}_k(\mF)$
for every mode $k$.

\subsection{Generating polynomials and matrices}
\label{sub:generatingPoly}

For cubic tensors, we give a brief review of generating polynomials,
generating matrices and their relationships to tensor decompositions.
More details can be found in \cite{NieLR14,NWZ23,NWZ22}.

We consider tensors in $\bC^{n_1\times n_2\times n_3}$.
Denote the vector variables
\begin{equation*}
x_1  \coloneqq (x_{1,1}, \ldots, x_{1,n_1} ), \quad
x_2 \coloneqq (x_{2,1}, \ldots, x_{2,n_2} ), \quad
x_3  \coloneqq (x_{3,1}, \ldots, x_{3,n_3} ).
\end{equation*}
A tensor $\mathcal{F}\in\bC^{n_1\times n_2\times n_3}$
can be equivalently indexed by multi-linear monomials
of the form $x_{1,i_1} x_{2,i_2} x_{3,i_3}$ such that
\begin{align} \label{def:labelF}
\mathcal{F}_{x_{1,i_1} x_{2,i_2} x_{3,i_3}} \, \coloneqq \,  \mF_{i_1 i_2 i_3}.
\end{align}
Let $r \coloneqq \rank ( \cF)  \le n_1$. For a subset $I \subseteq  \{1,2,3 \}$,
denote
\begin{equation}
\boxed{
\begin{array}{rcl}
 \mathbb{M}_{I} & \coloneqq & \Big \{\prod\limits_{j\in I} x_{j, l_j} :
   1 \le l_j \le   n_j \Big \}, \\
 \mathcal{M}_I & \coloneqq & \tspan \{\mathbb{M}_I\}, \qquad
  I^c  \,\, \coloneqq  \,\, \{1,2,3 \} \setminus  I .
 \end{array}
}
\end{equation}
Note that $\mathbb{M}_I$ is a set of multi-linear forms
and $\mathcal{M}_I$ is the subspace spanned by $\mathbb{M}_I$.
In particular, $\mathcal{M}_{  \{1,2,3\}  }$ is the subspace of
tri-linear forms in $(x_1, x_2, x_3)$.
We define the bi-linear operation $\langle \cdot, \cdot \rangle$
between $\mathcal{M}_{ \{1,2,3\} }$ and $\mathbb{C}^{n_1 \times n_2 \times n_3}$ such that
\begin{align}  	\label{polyten}
\langle ~\sum_{\mathclap{\scriptstyle \mu \in \mathbb{M}_{  \{1,2,3\}  }}}~c_{\mu} \mu, \mathcal{F}~ \rangle \coloneqq \sum_{\mathclap{\scriptstyle \mu \in
\mathbb{M}_{  \{1,2,3\}  } } } ~c_{\mu}\mathcal{F}_{\mu},
\end{align}
where each $c_{\mu}$ is a scalar
and $\mathcal{F}$ is labeled by monomials as in (\ref{def:labelF}).

For the given rank $r$, we denote the triple set
\be   \label{set:J}
J \; \coloneqq \; \left \{(i,j,k) \mid i \in [r],\, j= 2,3, \, 1<k \in [n_j]
\right \}.
\ee
The definition of generating polynomials and matrices is as follows.

\begin{definition}[\cite{NieLR14,NWZ23,NWZ22}]
Let $\mathcal{F} \in \mathbb{C}^{n_1 \times n_2 \times n_3}$ be a tensor. \\
(i) For a subset $I \subseteq \{1,2,3\}$,
a multi-linear form $p \in \mathcal{M}_I$
is called a \textit{generating polynomial} for $\mathcal{F}$ if
\begin{equation}  		\label{inner_p}
\langle pq,\mathcal{F} \rangle =0 \quad
\mbox{for all} \, \, q \in \mathbb{M}_{I^c} .
\end{equation}
(ii) A $r$-by-$|J|$ matrix
$
G = \big( G(\ell, \tau) \big)_{ \ell \in [r], \tau \in J},
$
is called a \textit{generating matrix} for $\cF$ if
\[
\sum_{\ell=1}^{r} G\big(\ell, (i,j,k) \big) x_{1,\ell}x_{j,1}
- x_{1,i}  x_{j,k}
\]
is a generating polynomial for every $\tau=(i,j,k) \in J$.
\end{definition}

We remark that $G$ is a generating matrix for $\cF$ if and only if
\be 	\label{linear_eq_g}
\sum_{\ell=1}^{r} G(\ell,\tau)\mathcal{F}_{x_{1,\ell}x_{j,1} \cdot \mu}
  =\mathcal{F}_{x_{1,i}  x_{j,k}  \cdot \mu}
\ee
for all $\mu \in \mathbb{M}_{\{1,j\}^c}$ and for all $\tau=(i,j,k) \in J$.
For $2\le j\le 3$, and $2\le k \le n_j$,
we denote the $r$-by-$r$ matrix
\be   \label{mjk}
M^{j,k}[G] \, \coloneqq \,
\bbm
G(1,(1,j,k)) & G(2,(1,j,k)) & \dots & G(r,(1,j,k)) \\
G(1,(2,j,k)) & G(2,(2,j,k)) & \dots & G(r,(2,j,k)) \\
\vdots & \vdots & \ddots & \vdots \\
G(1,(r,j,k)) & G(2,(r,j,k)) & \dots & G(r,(r,j,k)) \\
\ebm .
\ee
Note that $M^{j,k}[G]$ is a submatrix of $G^\top$.
For two distinct pairs $(j,k) \ne (j^\prime, k^\prime)$,
$M^{j,k}[G]$ and $M^{j^\prime, k^\prime}[G]$
do not share common entries of $G$.
For $j=2,3$, we define the following $\frac{ n_2  n_3 }{ n_j}$-by-$r$ matrices
\begin{equation}  \label{def:A_b}
\boxed{
\baray{rcl}
 A[\mF,j]  &  \coloneqq &
\Big( \mF_{x_{1,\ell}\cdot x_{j,1}\cdot \mu}
     \Big)_{\mu \in \mathbb{M}_{\{1,j\}^c}, 1\leq \ell \leq r}, \\
 B[\mF,j,k] & \coloneqq &
     \Big(\mF_{x_{1,\ell} \cdot x_{j,k}\cdot \mu}
      \Big)_{\mu \in \mathbb{M}_{\{1,j\}^c}, 1\leq \ell \leq r}.
\earay
}
\end{equation}
If $G$ is a generating matrix for $\cF$, then \eqref{linear_eq_g} implies
\be \label{linear_eq}
A[\mF,j] M^{j,k}[G]^\top \, = \, B[\mF,j,k]
\ee
for all $j = 2, 3$ and for all $2\le k\le n_j$.
The following theorem establishes the relationship between
generating matrices and tensor decompositions.

\begin{theorem}[\cite{NieLR14,NWZ23,NWZ22}]  \label{decom_to_Mjk}
Suppose $\mF =\sum_{i=1}^r {u}^{i,1} \otimes {u}^{i,2} \otimes {u}^{i,3}$
for vectors ${u}^{i,j} \in \bbC^{n_j}$. Suppose $r \leq n_1$
and {${u}^{i,2}_1 = {u}^{i,3}_1 = 1$} for all $i=1,\ldots,r$.
If the first $r$ rows of the factor matrix
$
\bbm
{u}^{1,1} & \cdots & {u}^{r,1}
\ebm
$
are linearly independent,
then there exists a generating matrix $G$ satisfying \eqref{linear_eq}
and such that
\begin{align}  	\label{Mjk[G]:eigeqn}
M^{j,k}[G] \cdot {u}^{i,1}_{1:r} \, = \,
{u}^{i,j}_k  \cdot {u}^{i,1}_{1:r}
\end{align}
for all $2\le j \le 3$, $2\le k \le n_j$ and $1\le i \le r$.
\end{theorem}

The equation \reff{Mjk[G]:eigeqn} means that each ${u}^{i,1}_{1:r}$,
{which denotes the subvector of entries of $u^{i,1}$
labeled from $1$ through $r$,}
is an eigenvector of $M^{j,k}[G]$ associated with the eigenvalue ${{u}^{i,j}_k}$.
When the first $r$ rows of $U^{(1)}$ are linearly independent,
the matrices $M^{j,k}[G]$ are simultaneously diagonalizable.
For a generic tensor $\mathcal{F}$ with rank $r \leq n_1$, Theorem~\ref{decom_to_Mjk}
implies there exists $G$ such that all $M^{j,k}[G]$
are simultaneously diagonalizable. Conversely, if we can find
$G$ such that all $M^{j,k}[G]$ are simultaneously diagonalizable,
then we can use the {common} eigenvectors of $M^{j,k}[G]$ to get
a tensor decomposition for $\cF$.
This is shown in \cite{NieLR14,NWZ23,NWZ22}.

\section{The tensor decomposition algorithm}
\label{sc:alg}

We focus on cubic order tensors in $\bC^{n_1\times n_2 \times n_3}$
with $n_1  \ge  n_2  \ge   n_3$. For a tensor
$\mF \in \bC^{n_1\times n_2 \times n_3}$ with the rank $r \le n_1$,
we aim at computing the rank decomposition
\be  \label{TDF:sec3}
\cF \, = \,  \sum_{i=1}^r {u}^{i,1}\otimes {u}^{i,2}\otimes {u}^{i,3}
\, = \, U^{(1)} \circ U^{(2)}\circ U^{(3)},
\ee
for factor matrices
$U^{(j)} = \bbm {u}^{1,j} & \cdots &  {u}^{r,j} \ebm$, $j = 1, 2, 3.$
Recall that $M^{j,k}[G]$ is the companion matrix defined in \eqref{mjk}
and $A[\cF,j]$, $B[\cF,j,k]$ are defined in \eqref{def:A_b}.
A generating matrix $G$ for $\mathcal{F}$ satisfies \eqref{linear_eq}.
In particular, for $j = 3$, it holds
\begin{equation}  \label{eq:solve G}
A[\cF,3] \,  M^{3,k}[G]^\top  =   B[\cF,3,k],
\quad k=2, \ldots, n_3 .
\end{equation}
By the notation in \eqref{def:A_b}, the above is equivalent to
\be  \label{eq: G-rewritten}
M^{3,k}[G] \ \cF_{1:r, 1:n_2, 1}   \, = \,   \cF_{1:r, 1:n_2, k},
\quad k=2, \ldots, n_3 .
\ee
We propose the following algorithm for computing tensor decompositions.

\begin{alg} \label{alg:order3}
(Compute tensor rank decompositions)

\begin{itemize}

\item [Input:]
A tensor $\cF\in \bC^{n_1\times n_2 \times n_3}$
with {$n_1 \ge n_2 \ge n_3$} and the rank $r \leq n_1$.

\item [Step~1]
Compute a generating matrix $G$ for $\cF$ such that
$M^{3,2}[G]$, \ldots, $M^{3,n_3}[G]$
are simultaneously diagonalizable.

\item [Step~2]
Compute $r$ linearly independent common eigenvectors ${v}_1,\ldots,{v}_r$
of matrices $M^{3,k}[G]$, $2 \le k \le n_3$.
For each $i = 1, \ldots, r$, let $\lambda_{k,i}$ be the eigenvalue of
$M^{3,k}[G]$ associated with the eigenvector ${v}_i$. Let
\be  \label{eq:solve ui,3}
{u}^{i,3} \, \coloneqq \,  (1, \lambda_{2,i},\ldots,\lambda_{n_3,i} ) .
\ee

\item [Step~3]
Compute vectors ${u}^{i,2}, i=1,\ldots,r$, from the linear equation
\begin{equation}\label{eq:solve w2}
 \cF_{1:r, 1:n_2, 1:n_3 } \, = \, \sum_{i=1}^r {v}_i \otimes{u}^{i,2} \otimes {u}^{i,3}.
\end{equation}

\item [Step~4]
Compute vectors ${w}^{i,1}, i=1,\ldots,r$, from the linear equation
\begin{equation}   \label{eq:solve w1}
 \cF_{r+1:n_1, 1:n_2, 1:n_3} \, = \,
 \sum_{i=1}^r {w}^{i,1}\otimes {u}^{i,2} \otimes {u}^{i,3}.
\end{equation}

\item [Output:] The tensor decomposition as in \reff{TDF:sec3}, where
${u}^{i,1}  \coloneqq  \bbm {v}_i \\  {w}^{i,1} \ebm$, $i = 1, \ldots, r.$

\end{itemize}

\end{alg}

{
Let $C_{\mathrm{gen}}$ be the arithmetic cost in Step~1.
It is typically hard to estimate $C_{\mathrm{gen}}$,
since solving quadratic equations does not have convenient complexity.
When $r \le \frac{1}{2}n_2n_3$, we will discuss it after Algorithm~\ref{alg:XP}.}
Computing common eigenvectors and the corresponding
mode-$3$ factor matrices costs $O(n_3r^3)$ flops.
The linear system in Step~3 has a common coefficient matrix of size
$(rn_3)\times r$ and $n_2$ right-hand sides.
Solving this linear system by the QR method costs $O(n_3r^3+n_2n_3r^2)$ flops.
If $n_1>r$, the linear
system in Step~4 has a common coefficient matrix of size
$(n_2n_3)\times r$ and $n_1-r$ right-hand sides, and costs
$O(n_2n_3r^2+(n_1-r)n_2n_3r)$ flops.
Step~4 is omitted when $n_1=r$.
So, Algorithm~\ref{alg:order3} costs
$
C_{\mathrm{gen}}+O\bigl(n_3r^3+n_1n_2n_3r\bigr)
$
flops.

We remark that Algorithm~\ref{alg:order3} is different from the work
\cite{NWZ23}. Algorithm~\ref{alg:order3} computes $G$ such that the matrices
$M^{3,k}[G]$, {for $2\le k \le n_3$,} are simultaneously diagonalizable.
In contrast, the work \cite{NWZ23} computes $G$ such that the matrices
$M^{j,k}[G]$, {for all $2\le j \le 3$ and $2\le k \le n_j$,}
are simultaneously diagonalizable.
In comparison, the method in \cite{NWZ23} is more computationally demanding.
Under some assumptions, {a rank decomposition for $\cF$
can be produced by Algorithm~\ref{alg:order3}. }

\begin{theorem}\label{thm:order3}
Let $\cF\in \bC^{n_1\times n_2 \times n_3}$
be a tensor with rank $r\le n_1$. Assume
$G$ satisfies \eqref{eq:solve G} and ${v}_1,\ldots,{v}_r$
are linearly independent common eigenvectors of $M^{3,2}[G]$, \ldots, $M^{3,n_3}[G]$.
Then, we have:
\begin{itemize}

\item [(i)] The equation \reff{eq:solve w2} has a unique solution
$(u^{1,2}, \ldots, u^{r,2})$.

\item [(ii)] If the factor vectors
$u^{1,1}_{1:r}, \ldots, u^{r,1}_{1:r}$  in \reff{TDF:sec3}
are linearly independent,
then the equation \reff{eq:solve w1} has a solution of
$(w^{1,1}, \ldots, w^{r,1})$.
Moreover, the vectors $u^{i,1}, u^{i,2}, u^{i,3}$
produced by Algorithm~\ref{alg:order3}
must satisfy the tensor decomposition equation~\reff{TDF:sec3}.

\end{itemize}
\end{theorem}
\begin{proof}
(i) Let $S = [ v_1 \,\, \cdots \,\, v_r ] \in \cpx^{r \times r}.$
Then, for each $k=2,\ldots, n_3$, the matrix
\begin{equation}\label{diagonal-lambda}
\Lambda_k   \, \coloneqq \,
\diag ( \lmd_{k,1}, \ldots, \lmd_{k,r}  ) \, = \, S^{-1} M^{3,k}[G] S
\end{equation}
is diagonal. Since $G$ satisfies \eqref{eq:solve G},
which is equivalent to \eqref{eq: G-rewritten}, the above implies
\begin{equation}\label{dddd}
S \Lambda_k  S^{-1} \cF_{1:r, 1:n_2, 1}   \  = \   \cF_{1:r, 1:n_2, k}
\end{equation}
for all $2\le k\le n_3$.
Let $y_1, \ldots, y_r \in \mathbb{C}^{n_2}$ be the vectors such that
\be \label{eq:def:y}
[ y_1 \,\, \cdots \,\, y_r ]^\top \  = \  S^{-1} \cF_{1:r, 1:n_2, 1}  .
\ee
Then, for all $2\le k\le n_3$, \eqref{dddd} implies
\begin{equation}\label{eeee}
\bbm v_1 & \cdots & v_r \ebm \diag ( \lmd_{k,1}, \ldots, \lmd_{k,r}  )
\bbm y_1^\top \\ \vdots \\ y_r^\top  \ebm
\  = \   \cF_{1:r, 1:n_2, k},
\end{equation}
which is equivalent to
\begin{equation*}
v_1 \lmd_{k,1} y_1^\top + \cdots + v_r \lmd_{k,r} y_r^\top   \  = \   \cF_{1:r, 1:n_2, k} .
\end{equation*}
The equation~\eqref{eq:def:y} implies
\[
v_1 y_1^\top + \cdots + v_r y_r^\top   \  = \   \cF_{1:r, 1:n_2, 1}.
\]
By enumerating \eqref{eeee} for $k= 2, \ldots, n_3$,
the above and \reff{eq:solve ui,3} imply
\begin{equation*}
  v_1 \otimes  y_1 \otimes  u^{1,3} + \cdots +  v_r \otimes  y_r \otimes  u^{r,3}
  \  = \   \cF_{1:r, 1:n_2, 1:n_3} .
\end{equation*}
This shows that \reff{eq:solve w2} has a solution such that
{$u^{i,2} = y_i$} for $i=1, \ldots, r$.
Note that $(u^{i,3})_1=1$ for $i=1, \ldots, r$.
Hence, for $k=1,\ldots, n_2$, the equation \reff{eq:solve w2} implies
\begin{equation*}
 \cF_{1:r, k, 1 } = \sum_{i=1}^r {v}_i ({u}^{i,2})_k =
  \bbm v_1 & \cdots & v_r \ebm \bbm u_k^{1,2}
  \\ \vdots \\ u_k^{r,2}  \ebm.
\end{equation*}
So, the values ${u}_k^{1,2}, \ldots,  {u}_k^{r,2}$ are uniquely determined,
since $v_1, \ldots, v_r$ are linearly independent.
So, the solution of \reff{eq:solve w2} is unique.

(ii) For the first factor matrix $U^{(1)}$ in \reff{TDF:sec3}, let
\[
U_0 \coloneqq U^{(1)}_{1:r,:} =
\bbm u^{1,1}_{1:r} & \cdots & u^{r,1}_{1:r} \ebm.
\]
The matrix $U_0$ is invertible by the assumption.
Let $V \coloneqq U^{(1)} U_{0}^{-1} {\in \cpx^{n_1 \times r}}$,
then \reff{TDF:sec3} implies
\begin{equation} \label{decomp-2}
 \cF = \left(U^{(1)} U_{0}^{-1} \right) \times_1   \left( U_0 \circ U^{(2)}\circ U^{(3)} \right)
= V \times_1  \cF_{1:r, 1:n_2, 1:n_3},
\end{equation}
where ``$\times_1$" is the mode-$1$ matrix-tensor product defined as
\be
{
V \times_1 (a_1 \otimes a_2 \otimes a_3) = (V a_1) \otimes a_2 \otimes a_3,
\quad \text{for} \quad  a_1 \in \cpx^{r},
\, a_2 \in \cpx^{n_2}, \, a_3 \in \cpx^{n_3} .
}
\ee
Let $W \coloneqq V_{r+1:n_1, 1: r}$, then
\eqref{decomp-2} and \reff{eq:solve w2} imply
\begin{equation} \label{decomp-3}
\cF_{r+1:n_1, 1:n_2, 1:n_3} \, = \,  W  \times_1  \cF_{1:r, 1:n_2, 1:n_3}
\, = \, \sum_{i=1}^r  (W v_i) \otimes{u}^{i,2} \otimes {u}^{i,3}.
\end{equation}
Hence, the equation \reff{eq:solve w1} has a solution
$w^{i,1} = W v_i$ for all $i=1, \ldots, r$.
Finally, the equations \eqref{decomp-2} and \eqref{decomp-3}
imply the vectors $u^{i,1}, u^{i,2}, u^{i,3}$
produced by Algorithm~\ref{alg:order3}
satisfy the tensor decomposition equation \reff{TDF:sec3}.
\end{proof}

\section{Computation of generating matrices}
\label{sc:findG}

We consider a tensor $\cF \in \cpx^{n_1 \times n_2 \times n_3}$ of rank $r$,
with decreasing dimensions $n_1 \ge n_2 \ge n_3$. To get a rank decomposition for $\cF$
by Algorithm~\ref{alg:order3}, we need to compute a generating matrix $G$
such that the matrices $M^{3,k}[G]$, $k=2, \ldots, n_3$,
are simultaneously diagonalizable.
This section discusses how to get such $G$.

When the rank $r \le n_2$, the matrix $M^{3,k}[G]$ can be fully determined
by the equation~\reff{eq:solve G} for a generic rank-$r$ tensor $\cF$.
As in \eqref{def:A_b}, we have
\[ A[\cF,3] = (\cF_{1:r,:,1})^\top \in \bC^{n_2 \times r}. \]
If $\cF$ has the decomposition \reff{TDF:sec3}, then
\begin{equation} \label{eq:A3}
\begin{aligned}
A[\cF,3] = &~ (\cF_{1:r,:,1})^\top= \sum_{i=1}^r
     {u}^{i,2} \cdot {u}^{i,3}_1  \cdot ({u}^{i,1}_{1:r})^\top  \\
     =& ~ \bbm {u}^{1,2}  & \cdots &  {u}^{r,2}  \ebm
    \diag ({u}^{1,3}_1, \ldots, {u}^{r,3}_1)
    \bbm {u}^{1,1}_{1:r}  & \ldots &  {u}^{r,1}_{1:r} \ebm^\top.
\end{aligned}
\end{equation}
This is equivalent to
$
A[\cF,3]^\top  = U^{(1)}_{1:r,:} \diag (U^{(3)}_{1,:} )  U^{(2)^\top}.
$
Hence, $A[\cF,3]$ has full column rank if both sets
$\{{u}^{i,1}_{1:r}\}_{i=1}^r$ and $\{{u}^{i,2}\}_{i=1}^r$
are linearly independent and $u^{i,3}_1\neq 0$ for all $1\le i \le r$.
They are genericity conditions when $r\le n_2$.
When $A[\cF,3]$ has full column rank,  the matrices $M^{3,k}[G]$
can be fully determined by \eqref{eq:solve G}.
How to compute tensor decompositions for the case $r \le n_2$
is discussed in the work \cite{NWZ23}.

For the case $n_2 < r \le n_1$, the matrix $A[\cF,3]$
has dimension $n_2 \times r$, so the linear system~\eqref{eq:solve G}
is underdetermined. Hence, $M^{3,k}[G]$
cannot be fully determined by \eqref{eq:solve G}.
In order to get a satisfactory $G$, we need to exploit the property that
$M^{3,2}[G]$, \ldots, $M^{3,n_3}[G]$ are simultaneously diagonalizable.
A necessary condition for this is that
these matrices commute each other, i.e.,
\be  \label{eq:commute}
 M^{3,k_1}[G]M^{3,k_2}[G]  -  M^{3,k_2}[G]M^{3,k_1}[G] \ = \ 0
\ee
for all $2 \le k_1 < k_2 \le n_3$.
This yields $\binom{n_3-1}{2}$ quadratic equations about $G$.

There are algebraic methods (see \cite{CLO07,sturmfels2002solving})
for solving polynomial equations. Typically, their computational cost
grows quickly as the tensor dimensions and ranks increase.
The equations \reff{eq:commute} can also be solved by nonlinear optimization methods.
These methods often suffer from
convergence to stationary points or local minimizers.
This phenomenon is well known in computational experience.

In this section, we solve the commutative equations
\eqref{eq:commute} by exploiting their special structures.
For notational convenience, we denote the matrices
\begin{eqnarray}
\label{mat:M3k}
M^{3,k}  & \coloneqq &  M^{3,k}[G]  \; \in \bC^{r\times r}, \quad k= 2, \ldots,n_3,   \\
\label{mat:Fk}
F_k      & \coloneqq & {\cF}_{1:r,1:n_2,k}
\in \bC^{r\times n_2}, \quad  k=1, \ldots, n_3.
\end{eqnarray}
The linear system \eqref{eq:solve G} can be equivalently written as
\begin{align}\label{eq:order3:mjk}
     M^{3,k}F_1  \,  =   \,  F_k, \quad  k= 2, \ldots,n_3 .
\end{align}
Suppose $\cF = U^{(1)} \circ U^{(2)} \circ U^{(3)}$ as in \eqref{TDF:sec3}.
Assume that $U^{(1)}_{1:r,:}$ is invertible, $U^{(2)}$ has full row rank
and the first row of $U^{(3)}$ has only nonzero entries, i.e.,
${u}^{i,3}_1 \neq 0$ for all $1 \le i \le r$. Note that
\begin{equation*}
F_1  \, = \, {\cF}_{1:r,1:n_2,1}
\, = \,  U^{(1)}_{1:r,:}  \diag (U^{(3)}_{1,:}) {U^{(2)} }^\top
\end{equation*}
has full column rank. Since $r > n_2$, we can pick a matrix
$P_1 \in \bC^{r \times (r-n_2)}$ such that
\be  \label{pick:C}
\tilde{F}_1   \coloneqq   \bbm  F_1 & P_1 \ebm  \in \bC^{r\times r}
\ee
is invertible. For each $k = 2, \ldots, n_3$,  let
\begin{align}\label{def:PkbyM3k}
P_k  \ \coloneqq  \  M^{3,k} P_1  \in \bC^{r\times (r-n_2)}.
\end{align}
Then, it holds
\begin{equation}   \label{equation: M3k}
M^{3,k}  \,  \tilde{F}_1 \  =  \  \bbm F_k & P_k \ebm.
\end{equation}
For $P_1,\ldots,P_{n_3}$ as above, the subtensor
$\mathcal{F}_{1:r,:,:} \in \mathbb{C}^{r \times n_2 \times n_3}$
is essentially extended to the new tensor
$\tilde{\mathcal{F}}  \in \mathbb{C}^{r \times r\times n_3}$ such that
\be  \label{def-hatF}
\tilde{\mathcal{F}}_{:,:,k} \,  \coloneqq  \,
\bbm F_k & P_k \ebm  \in \bC^{r\times r}, \quad  k = 1, \ldots, n_3 .
\ee

In the following, we treat $P_2, \ldots, P_{n_3}$ as new matrix variables.
{We select $P_1$ such that $\tilde{F}_1$ in \eqref{pick:C} is invertible,
so the inverse $\tilde{F}_1^{-1}$ is available and \eqref{equation: M3k} implies}
\begin{align}  \label{eq:M3k}
    M^{3,k}  \  =  \   \bbm F_k & P_k \ebm  \tilde{F}_1^{-1}.
\end{align}
The commutative equation \eqref{eq:commute} implies
\begin{eqnarray}
  && M^{3,i}M^{3,j} - M^{3,j}M^{3,i}  \label{MiMj=MjMi}  \\
  &=& \Big( \bbm F_i & P_i \ebm \tilde{F}_1^{-1} \bbm F_j & P_j \ebm -
        \bbm F_j & P_j \ebm \tilde{F}_1^{-1} \bbm F_i & P_i \ebm  \Big) \tilde{F}_1^{-1} \nn  \\
  &=& \Big( \bbm F_i & P_i \ebm   \bbm \tilde{F}_1^{-1} F_j & \tilde{F}_1^{-1} P_j \ebm -
        \bbm F_j & P_j \ebm \bbm \tilde{F}_1^{-1} F_i & \tilde{F}_1^{-1} P_i \ebm  \Big) \tilde{F}_1^{-1}  \nn  \\
  &=& 0  \nn
\end{eqnarray}
for all $2 \le i < j \le n_3$. Therefore, we get
\be    \label{commute-P}
\bbm F_i & P_i \ebm \tilde{F}_1^{-1}F_j -  \bbm F_j & P_j \ebm \tilde{F}_1^{-1}F_i = 0.
\ee
Since $P_1$ is known, the matrices $\tilde{F}_1$, $F_i$ and $F_j$
in \eqref{commute-P} are all available.
For each $k = 2, \ldots, n_3$, we write that
\be  \label{def-Fk1Fk2}
\tilde{F}_1^{-1}F_k   =  \bbm  F_k^{(1)} & F_k^{(2)}  \ebm^\top
=  \bbm  (F_k^{(1)})^\top \\ (F_k^{(2)})^\top \ebm, \quad
F_k^{(1)} \in \cpx^{n_2 \times n_2 }, \quad  F_k^{(2)} \in \cpx^{n_2 \times (r-n_2)} .
\ee
Therefore, the equation \eqref{commute-P} becomes
\begin{equation*}
F_i(F_j^{(1)})^\top + P_i(F_j^{(2)})^\top  \, =  \,
F_j(F_i^{(1)})^\top  + P_j(F_i^{(2)})^\top,
\end{equation*}
which can be rearranged as
\begin{align} \label{eq:lin expand}
F_j^{(2)} P_i^\top - F_i^{(2)} P_j^\top = F_i^{(1)} F_j^\top - F_j^{(1)} F_i^\top.
\end{align}
For $2 \le i < j \le n_3$, there are totally $ {n_3-1 \choose 2}$
matrix equations like \eqref{eq:lin expand},
about matrix variables $P_2,\ldots, P_{n_3}$.

The equation \eqref{eq:lin expand} has a pair of matrix variables $(P_i^\top, P_j^\top)$.
We order \eqref{eq:lin expand} in the lexicographical ordering of index pairs $(i,j)$,
where $2 \le i < j \le n_3$, i.e., in the order
\[
(2,3) \rightarrow (2,4) \rightarrow \cdots \rightarrow (2, n_3)
\rightarrow (3, 4) \rightarrow \cdots  \rightarrow  (3, n_3)
\rightarrow \cdots  \rightarrow (n_3-1, n_3).
\]
So, the linear system of all equations \eqref{eq:lin expand}
can be written as
\be   \label{eq: mAX}
\mathscr{A}(\cF)X  \,  =  \,  \mathscr{B}(\mathcal{F}),
\ee
where $\mathscr{A}(\cF)$ and $\mathscr{B}(\mathcal{F})$
are block matrices as {\scriptsize
\be    \label{commute_linear_system}
\mathscr{A}(\cF) \coloneqq
\bbm
    F^{(2)}_3 & -F^{(2)}_2 & 0 & \cdots & 0 & 0 \\
    F^{(2)}_4 & 0 & -F^{(2)}_2 & \cdots & 0 & 0 \\
    \vdots & \vdots & \vdots & \ddots & \vdots & \vdots  \\
    F^{(2)}_{n_3} & 0 & 0 & \cdots & 0 & -F^{(2)}_2 \\
    0 & F^{(2)}_4 & -F^{(2)}_3 & \cdots & 0 & 0\\
    \vdots &\vdots &\vdots &  \vdots & \vdots & \vdots\\
    0 & F^{(2)}_{n_3} &  0 & \cdots & 0 &  -F^{(2)}_3\\
    \vdots &\vdots &\vdots &  \vdots & \vdots & \vdots\\
    0 & 0 & 0 & \cdots & F^{(2)}_{n_3} & -F^{(2)}_{n_3-1}\\
\ebm,
\mathscr{B}(\mathcal{F}) \coloneqq
\bbm
F_2^{(1)} F_3^\top - F_3^{(1)} F_2^\top \\
F_2^{(1)} F_4^\top- F_4^{(1)} F_2^\top \\
\vdots \\
F_2^{(1)} F_{n_3}^\top- F_{n_3}^{(1)} F_2^\top \\
F_3^{(1)} F_4^\top-  F_4^{(1)} F_3^\top \\
\vdots \\
F_3^{(1)} F_{n_3}^\top-  F_{n_3}^{(1)} F_3^\top \\
\vdots \\
F_{n_3-1}^{(1)} F_{n_3}^\top - F_{n_3}^{(1)} F_{n_3-1}^\top \\
\ebm
\ee
\noindent}and
$X  \coloneqq  \bbm P_2 &  P_3  & \cdots  & P_{n_3} \ebm^\top$.
Denote the integers
\be \label{int:d1d2}
d_1 \coloneqq \frac{n_2(n_3-1)(n_3-2)}{2}, \quad
d_2 \coloneqq (r-n_2)(n_3-1).
\ee
The matrix $\mathscr{A}(\cF)$ is $d_1$-by-$d_2$
and $\mathscr{B}(\mathcal{F})$ is $d_1$-by-$r$.
%
%
Note $d_1 \geq d_2$ if and only if
\[
r  \, \le \,  n_2n_3/2.
\]
For the case $d_1 \ge d_2$ (i.e., $r \leq \frac{n_2n_3}{2}$),
we expect $\mathscr{A}(\cF)$ to have full column rank and
\eqref{eq: mAX} to have a unique solution,
so that $P_2, \ldots, P_{n_3}$ can be fully determined by \eqref{eq: mAX}.
However, for the case $d_1 < d_2$ (i.e., $r > \frac{n_2n_3}{2}$),
$P_2, \ldots, P_{n_3}$ cannot be fully determined by \eqref{eq: mAX},
since $\mathscr{A}(\cF)$ cannot have full column rank.

Summarizing the above, we get the following algorithm for computing $G$
for the case $d_1 \ge d_2$.

\begin{alg}  \label{alg:XP}
(Compute the generating matrix $G$.)

\begin{itemize}

\item [Input:]
A rank-$r$ tensor $\cF\in \bC^{n_1\times n_2 \times n_3}$ with
$n_2 < r \leq \min \{n_1,  \frac{1}{2} n_2n_3 \}.$

\item [Step~1] Select a {matrix} $P_1 \in \bC^{r \times (r-n_2)}$ such that
$\tilde{F}_1 =  \bbm F_1 & P_1 \ebm$ is invertible.

\item [Step~2] If $\mathscr{A}(\cF)$ has full column rank,
solve the linear system \reff{eq: mAX} for the unique solution
$X =  \bbm  P_2   &  P_3   &  \cdots  &  P_{n_3} \ebm^\top$.

\item [Step~3] For $k=2,\ldots, n_3$, let $G$ be such that
$
M^{3,k}[G] = \bbm F_k & P_k \ebm \tilde{F}_1^{-1}.
$
\end{itemize}
\end{alg}

Computing $\tilde F_1^{-1}F_k$ for $k=2,\ldots,n_3$
requires $O(r^3+n_2n_3r^2)$ flops.
Assembling the right-hand side of \reff{eq: mAX}
requires $O(n_2^2n_3^2r)$ flops.
The coefficient matrix $\mathscr{A}(\mathcal{F})$ has
$n_2(n_3-1)(n_3-2)/2$ rows and
$(r-n_2)(n_3-1)$ columns, with $n_2(n_3-1)(n_3-2)/2$ by $r$ right-hand sides.
Therefore, a shared QR factorization and the subsequent linear system solving require
\[
O\!\left(
n_2n_3^4(r-n_2)^2
+n_2n_3^3r(r-n_2)
\right)
\]
flops. Finally, forming all matrices $M^{3,k}$ requires
$O(n_3r^3)$ flops.
Since $r\leq \frac{1}{2}n_2n_3$, the total arithmetic complexity of
Algorithm~\ref{alg:XP} is
\[
O\!\left(
n_2n_3^4(r-n_2)^2
+n_2n_3^3r(r-n_2)
+n_2^2n_3^2r
+n_3r^3
\right).
\]

When $\mathscr{A}(\cF)$ has full column rank,
the linear system \reff{eq: mAX} has a unique solution $X$.
Then, the matrices $M^{3,k}[G]$ produced by Algorithm~\ref{alg:XP}
are simultaneously diagonalizable, under some genericity assumptions.
This is shown in the following.

\begin{theorem}\label{thm:algorithm3.5}
Let $\mathcal{F} \in \mathbb{C}^{n_1 \times n_2 \times n_3}$ be a rank-$r$ tensor
satisfying all assumptions in Theorem \ref{decom_to_Mjk}.
Suppose $P_1$ is selected as in \reff{pick:C} such that
$\tilde{F}_1 = \bbm F_1 & P_1 \ebm$ is invertible.
Then, we have:
\begin{itemize}

\item  [(i)] The linear system \reff{eq: mAX} has a solution
$X =  \bbm  P_2   &  P_3   &  \cdots  &  P_{n_3} \ebm^\top$
such that the matrices
\be   \label{hat-M}
 M^{3,k}[G]  \  =\   \bbm F_k & P_k \ebm  \tilde{F}_1^{-1}, \quad k=2, \ldots, n_3,
\ee
are simultaneously diagonalizable.

\item [(ii)] If $\mathscr{A}(\cF)$ has full column rank, then
\reff{eq: mAX} has a unique solution $X$ and the matrices
$M^{3,k}[G]$ in \reff{hat-M} are simultaneously diagonalizable.

\item [(iii)] In Algorithm~\ref{alg:order3}, if the above $M^{3,k}[G]$ are used,
then the output is a rank decomposition for $\cF$.
\end{itemize}

\end{theorem}
\begin{proof}
(i) Since $\mathcal{F}$ satisfies all assumptions in Theorem \ref{decom_to_Mjk},
there exists a generating matrix $\hat{G}$ of $\mathcal{F}$ such that
$M^{3,2}[\hat{G}], \ldots, M^{3, n_3}[\hat{G}]$
commute with each other, and they have $r$ linearly independent common eigenvectors
$u^{1,1}_{1:r},\ldots,u^{r,1}_{1:r}$.
Let
\[
\hat{P}_k  \, \coloneqq \,  M^{3,k}[\hat{G}] P_1, \quad  k=2,\ldots,n_3.
\]
Then $\hat{X} =  \bbm  \hat{P}_2   &  \hat{P}_3   &  \cdots  &  \hat{P}_{n_3} \ebm^\top$
is a solution to \eqref{eq: mAX}, because the matrices $M^{3,k}[\hat{G}]$ commute.
Clearly, they are simultaneously diagonalizable.

(ii) Since $\mathscr{A}(\cF)$ has full column rank,
the above $\hat{X}$ must be the unique solution to \eqref{eq: mAX}.
So, $M^{3,k}[G] = M^{3,k}[\hat{G}]$ and hence they are simultaneously diagonalizable.

(iii) The conclusion follows directly from Theorem \ref{thm:order3}.
\end{proof}

After the matrices $M^{3,2}[G], \ldots, M^{3,n_3}[G]$ are obtained,
a tensor decomposition for $\cF$
can be directly produced by Algorithm~\ref{alg:order3}.

\section{The full rank property of $\mathscr{A}(\cF)$}
\label{ssc:GPprop}

In this section, we show that the matrix $\mathscr{A}(\cF)$
as in \eqref{commute_linear_system} has full column rank
when $\cF$ is a generic rank-$r$ tensor.
Our main result is the following theorem.

\begin{theorem}  \label{Prop:AFlid}
Suppose the rank $r$ and dimensions are related as
\be \label{rel:n123:r}
n_1 \ge n_2 \ge n_3, \qquad
n_2 < r \le \min \bigl\{n_1, \frac{1}{2} n_2n_3 \bigr\}.
\ee
Let $\cF\in \bC^{n_1\times n_2 \times n_3}$
be a tensor with the rank decomposition \reff{TDF:sec3}.
Then, for generic vectors ${u}^{i,j}$ and $P_1\in \mathbb{C}^{r\times (r-n_2)}$,
the matrix $\mathscr{A}(\cF)$ as in \eqref{commute_linear_system} has full column rank.
\end{theorem}

Theorem~\ref{Prop:AFlid} implies that the assumptions in Theorem~\ref{thm:algorithm3.5}
hold generically when \reff{rel:n123:r} holds.
Therefore, Algorithm~\ref{alg:order3} together with Algorithm~\ref{alg:XP}
can compute a rank decomposition for a generic rank-$r$ tensor
for $r$ in the range of \reff{rel:n123:r}.
Here is an overview of the proof for Theorem~\ref{Prop:AFlid}.
Under the selection in \eqref{eq:conditions_Us},
the proof reduces to showing that $\hat{\mathscr{A}}_r$
as in \eqref{eq:Ahatr} has full column rank.
The matrix $\hat{\mathscr{A}}_r$ is independent of $n_1$,
so its full column rank property can be established
solely in terms of $n_2,n_3,r$.
Then we show this is true by Lemma~\ref{lemma:aux-genericA}
for the case $r=\lfloor n_2n_3/2\rfloor$ and
by Lemma~\ref{claim: reduction} for the case $r < \lfloor n_2n_3/2\rfloor$.
For clarity, we first give the proof for Theorem~\ref{Prop:AFlid}
by using Lemmas~\ref{lemma:aux-genericA} and \ref{claim: reduction},
which follow thereafter.

\begin{proof}[Proof of Theorem~\ref{Prop:AFlid}]
For generic ${u}^{i,j}$ and $P_1$, the matrix
$\tilde{F}_1 = \bbm   F_1 & P_1 \ebm$ is nonsingular and the entries of
$\mathscr{A}(\cF)$ are rational functions in entries of $\tilde{F}_1$.
The size of $\mathscr{A}(\cF)$ is $d_1$-by-$d_2$,
where $d_1,d_2$ are as in \reff{int:d1d2}.
By \reff{rel:n123:r}, we know $d_1 \ge d_2$,
so $\mathscr{A}(\cF)$ has full column rank if and only if
it has a $d_2\times d_2$ minor that is nonzero.
Each such minor is also a rational function in
$({u}^{i,1},{u}^{i,2},{u}^{i,3})_{i=1}^r$ and $P_1$.
If one of these rational functions is not identically zero,
then the set of $({u}^{i,1},{u}^{i,2},{u}^{i,3})_{i=1}^r$ and $P_1$ for
$\mathscr{A}(\cF)$ to have full column rank is nonempty and Zariski-open,
meaning that this property holds generically.
Therefore, it suffices to show there exist
$({u}^{i,1},{u}^{i,2},{u}^{i,3})_{i=1}^r$ and $P_1$
such that $\rank \, \mathscr{A}(\cF) = d_2$. Recall that
\[
U^{(j)} = \bbm {u}^{1,j}& \cdots & {u}^{r,j} \ebm \in \cpx^{n_j\times r},
\quad j=1,2,3.
\]
We partially {select} $U^{(1)}, U^{(2)}, U^{(3)}, P_1$ as
\begin{equation} \label{eq:conditions_Us}
U^{(1)}_{1:r,:} = I_r, \,\,
U^{(1)}_{r+1:n_1,:} = 0, \,\,
U^{(2)}_{:,1:n_2} =  I_{n_2},
\,U^{(3)}_{1,:} = \mathbf{1}_r, \,\,
P_1 =
\begin{bmatrix}
0_{n_2\times(r-n_2)}\\
I_{r-n_2}
\end{bmatrix},
\end{equation}
where $\mathbf{1}_r$ is the all-one vector of length $r$.
Then, we show that $\mathscr{A}(\cF)$ has full column rank for generic
choices of $U^{(2)}_{:,n_2+1:r}$ and $U^{(3)}_{2:n_3,:}$. Denote
\[
V \coloneqq  U^{(2)}_{:,n_2+1:r}\in\mathbb{C}^{n_2\times(r-n_2)}, \quad
D_k  \coloneqq \diag(U^{(3)}_{k,:})\in\mathbb{C}^{r\times r}, \,\,  k=1,\ldots,n_3.
\]
Then,
$
F_k = \cF_{1:r,:,k} = \sum_{s=1}^r U^{(3)}_{k,s}\, e_s \otimes U^{(2)}_{:,s}
 =D_k(U^{(2)})^\top .
$
Since $D_1 = I_r$, $F_1 = (U^{(2)})^\top $, the matrix
$\tilde{F}_1 = \bbm   (U^{(2)})^\top & P_1 \ebm$ is nonsingular and
\[
\tilde{F}_1^{-1} = \bbm   F_1 & P_1 \ebm^{-1} =
\bbm   I_{n_2} & 0 \\ V^{\top} & I_{r-n_2} \ebm^{-1} =
\bbm   I_{n_2} & 0 \\ -V^\top & I_{r-n_2} \ebm.
\]
Let
$
S \coloneqq (\tilde{F}_1^{-1})_{n_2+1:r,:}^\top = \bbm -V \\ I_{r-n_2} \ebm
\in \mathbb{C}^{r\times (r-n_2)},
$
then
\[
F_k^{(2)} = ((\tilde{F}_1^{-1}F_k)_{n_2+1:r,:})^\top =
(S^\top D_k (U^{(2)})^\top)^\top = U^{(2)}D_kS.
\]
Denote the matrix {\small
\be \label{eq:Ahatr}
\hat{\mathscr{A}}_r  \coloneqq
\bbm
U^{(2)}D_3S & -U^{(2)}D_2S & 0 & \cdots & 0 & 0 \\
U^{(2)}D_4S & 0 & -U^{(2)}D_2S & \cdots & 0 & 0 \\
\vdots & \vdots & \vdots & \ddots & \vdots & \vdots  \\
U^{(2)}D_{n_3}S & 0 & 0 & \cdots & 0 & -U^{(2)}D_2S \\
0 & U^{(2)}D_4S & -U^{(2)}D_3S & \cdots & 0 & 0\\
\vdots &\vdots &\vdots &  \vdots & \vdots & \vdots\\
0 & U^{(2)}D_{n_3}S &  0 & \cdots & 0 &  -U^{(2)}D_3S \\
\vdots &\vdots &\vdots &  \vdots & \vdots & \vdots \\
0 & 0 & 0 & \cdots & U^{(2)}D_{n_3}S & -U^{(2)}D_{n_3-1}S \\
\ebm.
\ee
\noindent}Under the selection \eqref{eq:conditions_Us},
we have $\mathscr{A}(\cF)=\hat{\mathscr{A}}_r$.
For fixed $n_2,n_3,r$, the size and entries of
$\hat{\mathscr{A}}_r$ are independent of $n_1$.
Thus, the remaining full-column-rank analysis involves only
$n_2,n_3,r$. The condition $n_1 \ge r$ is only used to
select $U^{(1)}$ as in \eqref{eq:conditions_Us}.
By Lemmas~\ref{lemma:aux-genericA} and
\ref{claim: reduction}, the matrix $\hat{\mathscr{A}}_r$
has full column rank for generic $V$ and generic diagonal
matrices $D_2,\ldots,D_{n_3}$ whenever
$n_2\ge n_3\ge 2$ and $n_2<r\le\lfloor n_2n_3/2\rfloor$.
Therefore, $\mathscr{A}(\cF)$ has full column rank for generic
$U^{(2)}_{:,n_2+1:r}$ and $U^{(3)}_{2:n_3,:}$, for all $r$
in the range \eqref{rel:n123:r}. As a result, for generic
${u}^{i,j}$ and $P_1$, the matrix $\mathscr{A}(\cF)$
has full column rank when $n_1,n_2,n_3,r$ satisfy \eqref{rel:n123:r}.
\end{proof}

We next present Lemmas~\ref{lemma:aux-genericA} and
\ref{claim: reduction}, which establish the generic full
column rank of $\hat{\mathscr{A}}_r$ independently of $n_1$.
For fixed $n_2$, define
\begin{equation} \label{fun:r*(n3)}
r^{\star}(n_3) \, \coloneqq \,
\left\lfloor n_2n_3/ 2 \right\rfloor.
\end{equation}
The two lemmas address the cases $r=r^{\star}(n_3)$ and
$n_2<r<r^{\star}(n_3)$ respectively.

\begin{lemma} \label{lemma:aux-genericA}
Let $n_2\ge n_3\ge 2$ and $r=r^{\star}(n_3)$.
For $V \in \bC^{n_2\times (r-n_2)}$, let
\be \label{lm:UVS}
U \coloneqq U^{(2)} = \bbm I_{n_2} & V \ebm \in \bC^{n_2\times r}, \quad
S = \bbm  -V \\ I_{r-n_2} \ebm \in \bC^{r\times (r-n_2)} .
\ee
Then, the matrix $\hat{\mathscr{A}}_r$ as in \reff{eq:Ahatr}
has full column rank for generic $V$ and generic diagonal matrices
$D_2,\ldots,D_{n_3}\in \bC^{r\times r}$.
\end{lemma}
\begin{proof}
Each entry of $\hat{\mathscr{A}}_r$ is a polynomial in entries of
$V,D_2,\ldots,D_{n_3}$.
The size of $\hat{\mathscr{A}}_r$ is $d_1$-by-$d_2$,
where $d_1,d_2$ are given in \reff{int:d1d2}.
Since $n_2\ge n_3\ge 2$ and
$r=\lfloor n_2n_3/2\rfloor$, we know $d_1 \ge d_2$,
so $\hat{\mathscr{A}}_r$ has full column rank if and only if
it has a $d_2\times d_2$ minor that is not identically zero.
Each such minor is also a polynomial in entries of $V,D_2,\ldots,D_{n_3}$.
If one of these minors is not identically zero,
then the set of $V,D_2,\ldots,D_{n_3}$ for
$\hat{\mathscr{A}}_r$ to have full column rank is non-empty Zariski-open,
i.e., this property holds for generic $V$ and $D_i$.
Therefore, it suffices to show the existence of
$V$ and diagonal $D_2,\ldots,D_{n_3}$ such that
$\hat{\mathscr{A}}_r$ has the full column rank $d_2$.

For the $U,V,S$ in \reff{lm:UVS}, we have
{\small \be  \label{eq:hatA}
\hat{\mathscr{A}}_r  \,  = \,
\bbm
UD_3S & -UD_2S & 0 & \cdots & 0 & 0 \\
UD_4S & 0 & -UD_2S & \cdots & 0 & 0 \\
\vdots & \vdots & \vdots & \ddots & \vdots & \vdots  \\
UD_{n_3}S & 0 & 0 & \cdots & 0 & -UD_2S \\
0 & UD_4S & -UD_3S & \cdots & 0 & 0\\
\vdots &\vdots &\vdots &  \vdots & \vdots & \vdots\\
0 & UD_{n_3}S &  0 & \cdots & 0 &  -UD_3S \\
\vdots &\vdots &\vdots &  \vdots & \vdots & \vdots \\
0 & 0 & 0 & \cdots & UD_{n_3}S & -UD_{n_3-1}S \\
\ebm .
\ee}
It has $n_3-1$ block columns and each block has $r-n_2$ columns.
We complete the proof by induction on $n_3$.
%
%

\medskip
\noindent\textbf{Base step $n_3=2$ and $3$.}
For $n_3=2$, $r^{\star}(2)=n_2$ and $r-n_2=0$.
Thus, $\hat{\mathscr{A}}_{r^\star(2)}$ has no columns
and has full column rank by convention.
%
%
For $n_3=3$, $r= r^{\star}(3)=\lfloor 3n_2/2\rfloor$ and
$
\hat{\mathscr{A}}_{r^\star(3)} \, = \,
\bbm UD_3S & -UD_2S\ebm .
$
Since $2n_2-r\ge r-n_2$, we can select
$V\in\bC^{n_2\times(r-n_2)}$ such that both
$V_{1:r-n_2,\,:}$ and $V_{r-n_2+1:n_2,\,:}$ have full column rank, and select
$
 D_2 = \diag \big(  0_{r-n_2}, \, I_{2n_2-r}, \, 0_{r-n_2} \big),
 D_3 = \diag \big( -I_{r-n_2}, \,  0_{2n_2-r},\,  0_{r-n_2} \big).
$
Then, $\hat{\mathscr{A}}_{r^\star(3)}$ has full column rank since
$
\hat{\mathscr{A}}_{r^\star(3)} = \bbm
V_{1:r-n_2,\,:} & 0 \\ 0 & V_{r-n_2+1:n_2,\,:}
\ebm .
$

\medskip
\noindent\textbf{Inductive step.}
Assume that, for the current value of $n_3$ and every $n_2\ge n_3$,
the matrix $\hat{\mathscr{A}}_{r^\star(n_3)}$
has full column rank for generic $V$ and generic diagonal matrices
$D_2,\ldots,D_{n_3}$. The induction proceeds from $n_3$ to $n_3+2$.
To complete the induction, we need to show that
$\hat{\mathscr{A}}_{r'}$ has full column rank generically
for every $n_2\ge n_3+2$, where
$
r'=r^\star(n_3+2)=r^\star(n_3)+n_2.
$
Let $r \coloneqq r^{\star}(n_3)$. To extend the construction of $U,V,S$ from
$n_3$ to $n_3+2$, we define
\[
U' \coloneqq \bbm U & W \ebm =\bbm I_{n_2} & V & W\ebm, \quad
 W \in \bC^{n_2\times(r'-r)}=\bC^{n_2\times n_2},
\]
\[
S' \coloneqq \bbm -V & -W \\ I_{r-n_2} & 0 \\ 0 & I_{n_2} \ebm,
\quad
D_k' \coloneqq \bbm D_k^{(0)} & & \\ & D_k^{(1)} & \\ & & D_k^{(2)} \ebm,
\]
where $D_k^{(0)},D_k^{(1)},D_k^{(2)}$ are diagonal matrices of lengths
$n_2$, $r-n_2$, $r'-r = n_2$ respectively, to be selected later.
Let $D_k \coloneqq \diag(D_k^{(0)},D_k^{(1)})$, then
\be \label{AkBk}
U' D_k' S'
= \Big[ \underbrace{ -D_k^{(0)} V + V D_k^{(1)} }_{A_k} \quad
\underbrace{ -D_k^{(0)} W + W D_k^{(2)} }_{B_k} \Big].
\ee
Note $A_k = U D_k S$. Construct $\hat{\mathscr{A}}_{r'}$
in the block pattern \eqref{eq:hatA}, with $n_3$ replaced by $n_3+2$
and each block $UD_kS$ replaced by $U'D_k'S'=\bbm A_k & B_k\ebm$.
The additional rows and columns arise from the blocks $B_k$
and the two new indices $n_3+1,n_3+2$.
After row and column permutations, we can get the new block matrix:
{\small
\be \label{eq:Aarrange}
\hat{\mathscr{A}}_{r'}'  \coloneqq  \begin{bmatrix}
    \hat{\mathscr{A}}_{r} & E_{12} \\
    E_{21} & E_{22}
\end{bmatrix},
\quad \text{where} \quad
E_{21} = \begin{bmatrix}
    A_{n_3+1} & 0 & \cdots & 0 \\
    0 & A_{n_3+1} & \cdots & 0 \\
    \vdots & \vdots & \ddots & \vdots \\
    0 & 0 & \cdots & A_{n_3+1} \\
    A_{n_3+2} & 0 & \cdots & 0 \\
    0 & A_{n_3+2} & \cdots & 0 \\
    \vdots & \vdots & \ddots & \vdots \\
    0 & 0 & \cdots & A_{n_3+2} \\
    0 & 0 & \cdots & 0
\end{bmatrix},
\ee
\[
E_{22} =
\begin{bmatrix}
    B_{n_3+1} & 0 & \cdots & 0 & -A_{2} & -B_{2} & 0 & 0\\
    0 & B_{n_3+1} & \cdots & 0 & -A_{3} & -B_{3} & 0 & 0\\
    \vdots & \vdots & \ddots & \vdots
        & \vdots & \vdots & \vdots & \vdots\\
    0 & 0 & \cdots & B_{n_3+1}
        & -A_{n_3} & -B_{n_3} & 0 & 0\\
    B_{n_3+2} & 0 & \cdots & 0
        & 0 & 0 & -A_{2} & -B_{2}\\
    0 & B_{n_3+2} & \cdots & 0
        & 0 & 0 & -A_{3} & -B_{3}\\
    \vdots & \vdots & \ddots & \vdots
        & \vdots & \vdots & \vdots & \vdots\\
    0 & 0 & \cdots & B_{n_3+2}
        & 0 & 0 & -A_{n_3} & -B_{n_3}\\
    0 & 0 & \cdots & 0
        & A_{n_3+2} & B_{n_3+2}
        & -A_{n_3+1} & -B_{n_3+1}
\end{bmatrix}.
\]\noindent}Note that
$\hat{\mathscr{A}}_{r'}'$ and $\hat{\mathscr{A}}_{r'}$
have the same column rank.

Let $\eta = e^{2\pi \mathrm{i}/n_2}$
and $c = r - n_2.$ Select $z_1, \ldots, z_c \in\bC$ such that the $2c$ numbers
$z_1, \ldots, z_c, \eta z_1, \ldots, \eta z_c$ are pairwise distinct.
Define the matrices
\[
H = \diag(1, \eta, \eta^2, \ldots, \eta^{n_2-1}) \in \mathbb{C}^{n_2 \times n_2},
\]
\[
D_k^{(0)}=
\begin{cases}
0, & k=2,\ldots,n_3-1,\\
H, & k=n_3,\\
0, & k=n_3+1,n_3+2,
\end{cases}
\qquad
D_k^{(2)}=
\begin{cases}
0, & k=2,\ldots,n_3,\\
I_{n_2}, & k=n_3+1,\\
H, & k=n_3+2,
\end{cases}
\]
\[
D_k^{(1)}=
\begin{cases}
\operatorname{diag}\bigl(z_1^{\,n_2(k-2)},\ldots,z_c^{\,n_2(k-2)}\bigr), & k=2,\ldots,n_3-1,\\
0, & k=n_3,n_3+1,n_3+2.
\end{cases}
\]
Then, it follows from \eqref{AkBk} that
\begin{equation}\label{AiBi}
A_k=
\begin{cases}
VD_k^{(1)}, & k=2,\ldots,n_3-1,\\
-HV, & k=n_3,\\
0, & k=n_3+1,n_3+2,
\end{cases}
\quad
B_k=
\begin{cases}
0, & k=2,\ldots,n_3-1,\\
-HW, & k=n_3,\\
W, & k=n_3+1,\\
WH, & k=n_3+2.
\end{cases}
\end{equation}
Hence, $E_{21}=0$ since  $A_{n_3+1}=A_{n_3+2}=0$.
It remains to make both diagonal blocks in \eqref{eq:Aarrange}
have full column rank. The inductive hypothesis gives generic full column rank
of $\hat{\mathscr{A}}_r$. We next show $E_{22}$ has full column rank generically,
by an explicit construction. A common parameter choice satisfying
both full column rank conditions will be obtained at the end by intersecting two nonempty
Zariski-open subsets of the same parameter space.

Next, we choose $W = C^{-1}$, where $C$ is the Vandermonde matrix
with distinct nodes $1,\eta,\ldots,\eta^{n_2-1}$, i.e.,
\[
C \coloneqq  \big(\eta^{ij} \big)_{ 0 \le i, j \le  n_2-1 }.
\]
Let $R \coloneqq W H W^{-1}$.
Since $B_{n_3+1}=W$ and $B_{n_3+2}=WH$, we get
\[
   R B_{n_3+1} = WHW^{-1}W = WH = B_{n_3+2}.
\]
Subtracting $R$ times each of the first $n_3-1$ block rows
from the corresponding block row among the next $n_3-1$
block rows eliminates the blocks $B_{n_3+2}$ and yields
{\small
\[
E_{22}' =
\begin{bmatrix}
    B_{n_3+1} & 0 & \cdots & 0
        & -A_{2} & -B_{2} & 0 & 0\\
    0 & B_{n_3+1} & \cdots & 0
        & -A_{3} & -B_{3} & 0 & 0\\
    \vdots & \vdots & \ddots & \vdots
        & \vdots & \vdots & \vdots & \vdots\\
    0 & 0 & \cdots & B_{n_3+1}
        & -A_{n_3} & -B_{n_3} & 0 & 0\\
    0 & 0 & \cdots & 0
        & RA_{2} & RB_{2} & -A_{2} & -B_{2}\\
    0 & 0 & \cdots & 0
        & RA_{3} & RB_{3} & -A_{3} & -B_{3}\\
    \vdots & \vdots & \ddots & \vdots
        & \vdots & \vdots & \vdots & \vdots\\
    0 & 0 & \cdots & 0
        & RA_{n_3} & RB_{n_3} & -A_{n_3} & -B_{n_3}\\
    0 & 0 & \cdots & 0
        & A_{n_3+2} & B_{n_3+2}
        & -A_{n_3+1} & -B_{n_3+1}
\end{bmatrix},
\]\noindent}which has the same column rank as $E_{22}$.
Since $B_{n_3+1}=W$ is nonsingular,
$E_{22}'$ has full column rank if and only if its lower right block matrix
\[
Q \coloneqq {\footnotesize
\begin{bmatrix}
    RA_{2} & RB_{2} & -A_{2} & -B_{2}\\
    \vdots & \vdots & \vdots & \vdots  \\
    RA_{n_3} & RB_{n_3}& -A_{n_3} & -B_{n_3}\\
    A_{n_3+2} & B_{n_3+2} & -A_{n_3+1} & -B_{n_3+1}
\end{bmatrix}
=
\begin{bmatrix}
    RVD_2^{(1)} & 0 & -VD_2^{(1)} & 0\\
    \vdots & \vdots & \vdots & \vdots  \\
    RVD_{n_3-1}^{(1)} & 0 & -VD_{n_3-1}^{(1)} & 0\\
    -RHV & -RHW & HV & HW\\
    0 & WH & 0 & -W
\end{bmatrix}}
\]
has full column rank, where the second equality follows from \eqref{AiBi}.
Note that $Q$ consists of the last $4$ block columns and the last $n_3$ block rows of $E_{22}'$.
To show $Q$ has full column rank, we select $V=WL$
where $L\in\mathbb{C}^{n_2\times c}$ is defined as
\[
L_{ij} = (z_j)^i \quad \text{ for } \quad
i=0,\ldots,n_2-1, \, \, j=1,\ldots,c.
\]
In what follows, the subscripts of $Q$ refer to block rows
and block columns.
Extracting first and third block columns from the first
$n_3-2$ block rows, we obtain
\begin{align*}
Q^{(1)} & \coloneqq (I_{n_3-2}\boxtimes W^{-1})
\bbm Q_{1:n_3-2,\,1} & -Q_{1:n_3-2,\,3} \ebm \\
&= \begin{bmatrix}
W^{-1}RVD_2^{(1)} & W^{-1}VD_2^{(1)} \\
 \vdots & \vdots \\
W^{-1}RVD_{n_3-1}^{(1)} & W^{-1}VD_{n_3-1}^{(1)}
\end{bmatrix}
= \begin{bmatrix}
HLD_2^{(1)} & LD_2^{(1)} \\
 \vdots & \vdots \\
HLD_{n_3-1}^{(1)} & LD_{n_3-1}^{(1)}
\end{bmatrix},
\end{align*}
where we used $W^{-1}V=L$ and
\[ W^{-1}RV=W^{-1}(WHW^{-1})V=HW^{-1}V=HL. \]
For $i=0,\ldots,n_2-1$, $j=1,\ldots,r-n_2$ and $k=2,\ldots,n_3-1$, it holds
\[
(LD_k^{(1)})_{ij} = L_{ij}(D_k^{(1)})_{jj} = (z_j)^{i}\,(z_j)^{\,n_2(k-2)} = (z_j)^{\,n_2(k-2)+i}.
\]
Setting $l = n_2(k-2)+i$ for $k=2,\ldots,n_3-1$ and $i=0,\ldots,n_2-1$,
the exponent $l$ runs through $0,1,\ldots,n_2(n_3-2)-1$.
Then, it follows from $\eta^{n_2}=1$ that
\[
(HLD_k^{(1)})_{ij} = \eta^{i} z_j^{\,l} = \eta^{\,n_2(k-2)+ i}z_j^{\,l}
  = (\eta z_j)^{\,l}.
\]
Therefore, $(Q^{(1)})^T$ is the Vandermonde matrix with
the $2(r-n_2)$ pairwise distinct nodes
$\eta z_1,\ldots,\eta z_{r-n_2},z_1,\ldots,z_{r-n_2}.$
Since $2(r-n_2)\le n_2(n_3-2)$, $Q^{(1)}$ has full column rank.

It remains to show that the second and fourth block
columns are independent on the last two block rows.
By an invertible transformation to this submatrix, the matrix
$Q^{(2)} \coloneqq  (I_{2}\boxtimes W^{-1}) [Q_{n_3-1:n_3,\,2}
\quad  Q_{n_3-1:n_3,\,4}]$ is
\begin{align*}
Q^{(2)}
= \bbm -W^{-1}RHW & & W^{-1}HW \\ W^{-1}WH & & -W^{-1}W \ebm
= \bbm -HW^{-1}HW && W^{-1}HW \\ H && -I_{n_2} \ebm.
\end{align*}
Then, adding the second block column times $H$ to the first one yields
\[
\left[ \begin{array}{ccc}
W^{-1}HWH - HW^{-1}HW & & W^{-1}HW \\  0 & & -I_{n_2}
\end{array}
\right].
\]
Recall that $C=(\eta^{ij})_{0\le i,j\le n_2-1}$,
$H=\diag(1,\eta,\ldots,\eta^{n_2-1})$, and $W=C^{-1}$.
Since $\eta^{n_2}=1$, the $(i,j)$th entry of $CH$ is
\[
(CH)_{ij}=\eta^{(i+1)j}
=C_{(i+1)\bmod n_2,j},
\qquad 0\le i,j\le n_2-1.
\]
Thus, $CH$ is obtained by moving the first row of $C$
to the bottom, showing
$
W^{-1}HW=CHC^{-1}
=\begin{bmatrix}
0&I_{n_2-1}\\
1&0
\end{bmatrix}
$
and $
(W^{-1}HW)H = \eta H(W^{-1}HW).
$
Hence,
\[
W^{-1}HWH-HW^{-1}HW \, = \, (\eta-1)HW^{-1}HW,
\]
The above matrix is nonsingular, so is $Q^{(2)}$.

Finally, we reorder the block columns of $Q$
{in the ordering $1,3,2,4$},
multiply the original third block column by $-1$,
and premultiply each block row by $W^{-1}$.
These invertible operations transform $Q$ into
$
\begin{bmatrix}
Q^{(1)} & 0  \\  Q^{(3)} & Q^{(2)}
\end{bmatrix}
$
for some matrix $Q^{(3)}$.
Since $Q^{(1)}$ has full column rank and $Q^{(2)}$
is nonsingular, this block lower triangular matrix
has full column rank.
Therefore, $Q$, $E_{22}'$, and $E_{22}$ all have full column rank.

Consider the parameter space $\mathcal{P}$ consisting of
\[
V,\ W,\
\bigl(D_k^{(0)},D_k^{(1)},D_k^{(2)}\bigr)_{k=2}^{n_3},
\ D_{n_3+1}^{(2)},\ D_{n_3+2}^{(2)},
\]
where all $D_k^{(j)}$ are diagonal, while
\[
D_{n_3+1}^{(0)}=D_{n_3+2}^{(0)}=0,
\qquad
D_{n_3+1}^{(1)}=D_{n_3+2}^{(1)}=0.
\]
The remaining zero values used in the explicit construction
are not imposed on $\mathcal{P}$. Since the entries of $E_{22}$ are polynomial in these
parameters, the construction shows that $E_{22}$ has
full column rank on a nonempty Zariski-open subset of $\mathcal{P}$.
By the inductive hypothesis, the same is true of $\hat{\mathscr{A}}_r$.
These two nonempty Zariski-open subsets have nonempty intersection. For a parameter choice in this intersection, $E_{21}=0$
and both diagonal blocks in \eqref{eq:Aarrange} have
full column rank. Consequently, $\hat{\mathscr{A}}_{r'}'$ has full column rank,
and so does $\hat{\mathscr{A}}_{r'}$.
This completes the induction proof.
\end{proof}

For fixed $n_2$ and $n_3$, the number of columns of
$\hat{\mathscr{A}}_r$ as in \eqref{eq:Ahatr} varies with $r$.
To make this dependence explicit, write its constituent blocks as
\begin{equation} \label{define-hat-A-r}
A_k^{(r)} \coloneqq
\bbm I_{n_2} & V^{(r)} \ebm
D_{k,r}
\begin{bmatrix}
-V^{(r)}\\
I_{r-n_2}
\end{bmatrix},
\qquad k=2,\ldots,n_3,
\end{equation}
where $V^{(r)}\in\bC^{n_2\times(r-n_2)}$
and $D_{k,r}\in\bC^{r\times r}$ is diagonal.

\begin{lemma}\label{claim: reduction}
Let $n_2\ge n_3\ge 2$ and
$n_2<r<r^{\star}(n_3)$.
Then $\hat{\mathscr{A}}_r$ as in \reff{eq:Ahatr} has full column rank
for generic $V^{(r)}$ and generic diagonal matrices
$D_{2,r},\ldots,D_{n_3,r}\in\bC^{r\times r}$.
\end{lemma}
\begin{proof}
Let $r^*=r^{\star}(n_3)$.
By Lemma~\ref{lemma:aux-genericA}, there exist
$V^{(r^*)}$ and diagonal matrices
$D_{2,r^*},\ldots,D_{n_3,r^*}$
for which $\hat{\mathscr{A}}_{r^*}$ has full column rank.
Fix an integer $r$ with $n_2<r<r^*$ and define
\begin{equation} \label{vvvddd}
V^{(r)} \coloneqq (V^{(r^*)})_{:,\,1:r-n_2},
\qquad
D_{k,r} \coloneqq  (D_{k,r^*})_{1:r,\,1:r},
\quad k=2,\ldots,n_3.
\end{equation}
We show that $\hat{\mathscr{A}}_r$ has full column rank under this truncation.
For each $k$, partition
\[
D_{k,r^*}
=\operatorname{diag}
\bigl(D_{k,r^*}^{(0)},D_{k,r^*}^{(1)}\bigr),
\]
where the diagonal blocks $D_{k,r^*}^{(0)}$ and $D_{k,r^*}^{(1)}$
have sizes $n_2\times n_2$ and
$(r^*-n_2)\times(r^*-n_2)$, respectively.
Then
\[
A_k^{(r^*)}
=-D_{k,r^*}^{(0)}V^{(r^*)}
 +V^{(r^*)}D_{k,r^*}^{(1)}.
\]
Since $D_{k,r^*}^{(1)}$ is diagonal, the truncation
in \eqref{vvvddd} gives
\[
A_k^{(r)}
=-D_{k,r^*}^{(0)}V^{(r)}
  +V^{(r)}
   (D_{k,r^*}^{(1)})_{1:r-n_2,\,1:r-n_2}=(A_k^{(r^*)})_{:,\,1:r-n_2}.
\]
Since $\hat{\mathscr{A}}_r$ is obtained from
$\hat{\mathscr{A}}_{r^\ast}$ by keeping the first
$r-n_2$ columns in each of its $n_3-1$ block columns,
the full column rank of $\hat{\mathscr{A}}_{r}$
follows from that of $\hat{\mathscr{A}}_{r^*}$.
\end{proof}

\section{Numerical Experiments}
\label{sc:example}

In this section, we provide numerical experiments of
using the generating polynomial (GP) method
(i.e., Algorithm~\ref{alg:order3}, together with Algorithm~\ref{alg:XP})
to compute tensor decompositions for tensors in
$\cpx^{n_1 \times n_2 \times n_3}$ with rank $r$ such that
\be \label{range:n1n2n3r}
n_1 \ge n_2 \ge n_3, \quad
 r \leq \min \big\{ n_1,\frac{1}{2} n_2n_3  \big \}.
\ee
{In computation, the matrix {$P_1$} is either specified explicitly or
selected randomly with entries obeying the standard normal distribution.}
We compare the performance of GP with some state-of-the-art methods in the literature,
such as the generalized eigenvalue decomposition (GEVD) method
\cite{ALinkBetween} ({\tt cpd\_gevd} in {\tt Tensorlab} \cite{TensorLab}),
the nonlinear least squares (NLS) method ({\tt cpd\_nls} in {\tt Tensorlab} \cite{TensorLab}),
the Normal Form (NF) method ({\tt cpd\_hnf} in \cite{telen2021normal}),
and the Domanov and De Lathauwer’s (DDL) method \cite{domanov2017canonical}
({\tt cpd3\_gevd} in {\tt Tensorlab}$^+$ \cite{TensorlabPlus}).
For a test tensor $\cF$ with the  computed factor matrices
$U^{(1)}, U^{(2)}, U^{(3)}$, the decomposition accuracy is measured as
\[
\texttt{err-abs}  =
\lVert \mathcal{F}- U^{(1)}\circ U^{(2)}\circ U^{(3)} \rVert,
\quad
\texttt{err-rel} =  \texttt{err-abs} / \lVert \mathcal{F} \rVert.
\]
{Here, the tensor norm $\| \mF \|$ is defined as
$(\sum_{i_1,i_2,i_3} |\mF_{i_1i_2i_3}|^2)^{1/2}$.}
If the $\texttt{err-rel}$ of a tensor decomposition is less than $ 10^{-6}$,
we consider the computation as successful.
All computations are conducted in
{\tt MATLAB} R2023b or {\tt Julia} $1.11.7$
on a Mac Mini Desktop with M2 Pro chip,32GB RAM.

\begin{example} \label{Example-433} \rm
Consider the tensor $\mathcal{F}\in\mathbb{C}^{4\times3\times3}$
whose entries are
\[
\mathcal{F}_{i_1i_2i_3}
=
3^{i_1-i_2+i_3}
+\frac{i_1}{i_2}
+\frac{i_2}{i_3}
+\frac{i_3}{i_1},
\qquad
1\le i_1\le4,\quad 1\le i_2,i_3\le3.
\]
Its mode-$1$ flattening matrix
$\operatorname{Flat}_1(\mathcal{F})\in\mathbb{C}^{4\times9}$
has full row rank, so $\operatorname{rank}(\mathcal{F}) \ge 4$.
Therefore, we apply Algorithms~\ref{alg:order3} and~\ref{alg:XP} with $r=4$.
Let $F_k:=\mathcal{F}_{:,:,k}$ for $k=1,2,3$ and select
$
P_1=\begin{bmatrix}0&0&0&1\end{bmatrix}^{\top}.
$
The matrix $\widehat{F}_1=[F_1\ P_1]$ is nonsingular.
Solving~\eqref{eq: mAX} gives
\[
P_2=\frac{1}{22}
\begin{bmatrix}-39&-19&9&105\end{bmatrix}^{\top},
\qquad
P_3=\frac{1}{33}
\begin{bmatrix}-86&-2&154&625\end{bmatrix}^{\top}.
\]
Using these completion vectors in~\eqref{eq:M3k},
we get $M^{3,2}$, $M^{3,3}$ respectively as
{\small
\[
\frac{1}{88}
\begin{bmatrix}
501&-1114&813&-156\\
261&-642&501&-76\\
189&-474&293&36\\
93&14&-483&420
\end{bmatrix},
\quad
\frac{1}{66}
\begin{bmatrix}
615&-1402&981&-172\\
309&-688&405&-4\\
165&-154&-297&308\\
-87&1226&-2367&1250
\end{bmatrix}.
\]}
They are simultaneously diagonalized by the common eigenvector matrix:
{\small
\[
V =
\begin{bmatrix}
1&1&1&3\\
1&2&\frac12&9\\
1&3&\frac13&27\\
1&4&\frac14&81
\end{bmatrix}.
\]}
The eigenvalue decompositions of $M^{3,2}$, $M^{3,3}$ are
\[
V^{-1}M^{3,2}V
=\operatorname{diag}\!\big(\frac{1}{2},1,2,3 \big),
\qquad
V^{-1}M^{3,3}V
=\operatorname{diag}\!\big(\frac{1}{3},1,3,9\big).
\]
By Algorithm~\ref{alg:order3}, we get
$
\mathcal{F}=U^{(1)}\circ U^{(2)}\circ U^{(3)},
$
where $U^{(1)}=V$ and
\[
U^{(2)}=
\begin{bmatrix}
1&1&1&1\\
2&\frac12&1&\frac13\\
3&\frac13&1&\frac19
\end{bmatrix},
\qquad
U^{(3)}=
\begin{bmatrix}
1&1&1&1\\
\frac12&1&2&3\\
\frac13&1&3&9
\end{bmatrix}.
\]
The above tensor decomposition confirms
$\operatorname{rank}(\mathcal{F})=4$.
\end{example}

\begin{example} \rm \label{Example-543-small}
Consider the tensor $\mathcal{F}\in\mathbb{C}^{5\times4\times3}$
whose frontal matrices are
{\small
\[
\bigl[\mathcal{F}_{:,:,1}\mid\mathcal{F}_{:,:,2}\mid\mathcal{F}_{:,:,3}\bigr]
\, =  \,
\begingroup\setlength{\arraycolsep}{3pt}
\left[\begin{array}{rrrr|rrrr|rrrr}
0 & 0 & 0 & 2 & 0 & 1 & 2 & 1 & 1 & 1 & 1 & -1 \\
-1 & 0 & 0 & 1 & -1 & 0 & 0 & 1 & 1 & 0 & 0 & -1 \\
0 & 0 & -1 & 0 & -1 & 1 & 2 & 0 & 2 & -2 & -1 & 0 \\
0 & -1 & 1 & 0 & -1 & 0 & 0 & 1 & 1 & 0 & 0 & -1 \\
0 & 0 & -2 & -1 & -2 & 1 & 0 & -1 & 0 & -2 & -2 & 1
\end{array}\right]
\endgroup.
\]}
Its mode-$1$ flattening matrix $\mathrm{Flat}_1(\mathcal{F})$
has full row rank, so $\operatorname{rank}(\mathcal{F}) \ge 5$.
We apply Algorithms~\ref{alg:order3} and~\ref{alg:XP} with $r=5$.
Let $F_k=\mathcal{F}_{:,:,k}$ for $k=1,2,3$,
and select $P_1= [0 \quad 0 \quad 0 \quad 0\quad 1 ]^\top$.
Then, $\widehat F_1=[F_1\ P_1]$ is nonsingular.
Solving~\eqref{eq: mAX} gives
\[
P_2=[-3 \quad  0 \quad -1 \quad 0 \quad 1 ]^\top,
\qquad
P_3=[-2 \quad 0 \quad 2 \quad 0 \quad  3]^\top.
\]
The matrices $M^{3,2}$ and $M^{3,3}$ obtained from~\eqref{eq:M3k} are
{\small
\[
M^{3,2}=
\begin{bmatrix}
-1 & 0 & 3 & -1 & -3 \\
0 & 1 & 0 & 0 & 0 \\
-1 & 1 & -1 & -1 & -1 \\
0 & 1 & 0 & 0 & 0 \\
-1 & 2 & -3 & -1 & 1
\end{bmatrix},
\qquad
M^{3,3}=
\begin{bmatrix}
-1 & -1 & 2 & -1 & -2 \\
0 & -1 & 0 & 0 & 0 \\
2 & -2 & -1 & 2 & 2 \\
0 & -1 & 0 & 0 & 0 \\
2 & 0 & -2 & 2 & 3
\end{bmatrix}.
\]}
They are simultaneously diagonalized by the eigenvector matrix
{\small
\[
V =
\begin{bmatrix}
0 & 1 & -1 & -1 & 1 \\
0 & 0 & 0 & -1 & 0 \\
1 & -1 & 0 & 0 & 0 \\
0 & 0 & 1 & -1 & 0 \\
1 & -1 & 0 & 1 & -1
\end{bmatrix}.
\]}
Their eigenvalues are given as
\[
V^{-1}M^{3,2}V=\operatorname{diag}(-2,-1,0,1,2),
\qquad
V^{-1}M^{3,3}V=\operatorname{diag}(1,-1,0,-1,1).
\]
By Algorithm~\ref{alg:order3}, we get the tensor decomposition
$\mathcal{F}=U^{(1)}\circ U^{(2)}\circ U^{(3)}$, where $U^{(1)}=V$ and
{\small
\[
U^{(2)}=
\begin{bmatrix}
1 & 1 & 1 & 1 & 1 \\
-1 & -1 & -1 & 0 & 0 \\
-1 & 0 & 1 & 0 & 1 \\
0 & 0 & -1 & -1 & 0
\end{bmatrix},
\qquad
U^{(3)}=
\begin{bmatrix}
1 & 1 & 1 & 1 & 1 \\
-2 & -1 & 0 & 1 & 2 \\
1 & -1 & 0 & -1 & 1
\end{bmatrix}.
\]}
The decomposition confirms $\operatorname{rank}(\mathcal{F})=5$.
\end{example}

In the following, we compare the GP method with some
state-of-the-art methods for computing tensor decompositions.
For a given rank $r$, we generate a random {complex} tensor $\mF$ such that{
\be \label{randF}
\mF \, = \, U^{(1)} \circ U^{(2)} \circ U^{(3)},
\quad U^{(i)} \in \mathbb{C}^{n_i \times r}~\mathrm{or~}\in \mathbb{R}^{n_i \times r}.
\ee
For each $i=1, 2, 3$, the random scalars $\alpha_i,\beta_i$ are generated
obeying the Gaussian distribution {$\mc{N}(0,9)$}.
The real and imaginary parts of each entry of $U^{(i)}$
are selected as samples of Gaussian distributions
$\mc{N}(\alpha_i,1)$ and $\mc{N}(\beta_i,1)$ respectively.
When generating real tensors we only keep the real part of each factor matrices in \eqref{randF}.}

\begin{example}  \rm
We compare the performance of
the GP method with the GEVD method \cite{ALinkBetween,LeuRosAbe93},
which is implemented in {\tt Tensorlab} \cite{TensorLab}
when the rank $r \le n_2 \le n_1$.
{For each case of $(n_1, n_2, n_3, r)$ in Table~\ref{Table:case1},
we generate $50$ instances of random complex $\mF$ as in \reff{randF}.}
Both GP and GEVD methods are able to compute rank decompositions for such $\mF$.
The average CPU time (in seconds) for both methods
is reported in Table~\ref{Table:case1}.
Both GP and GEVD methods can successfully get tensor decompositions
for all instances. The GP method takes less computational time.
\begin{table}[htp]
\centering
\caption{Comparison between the GP and GEVD methods.}
\label{Table:case1}
\begin{tabular}{||c|c|r|r||} \hline
 dimension & rank &  GP    &   GEVD   \\ \hline
$(n_1,n_2,n_3)$  & $r$  & \text{CPU time}   &  \text{CPU time} \\ \hline
$(100,100,100)$  &  $100$   &    $1.49$   &  $5.66$    \\  \hline
$(200,200,100)$  &  $200$   &    $6.29$   &  $22.61$   \\  \hline
$(300,300,200)$  &  $300$   &   $31.34$   &  $124.76$   \\  \hline
$(500,400,300)$  &  $400$   &  $123.52$   &  $535.06$  \\  \hline
$(500,500,400)$  &  $500$   &  $270.08$   &  $941.17$  \\  \hline
\end{tabular}
\end{table}
\end{example}

\begin{example}  \rm  \label{examp:case2}
We compare the GP with the following
state-of-the-art methods:

\begin{itemize}

\item \textbf{The classical nonlinear least squares (NLS) method}
(implemented in {\tt Tensorlab} \cite{TensorLab}).
We used the function {\tt cpd\_nls} provided by the software {\tt Tensorlab}
to implement nonlinear optimization methods.
The initial points for {\tt cpd\_nls}  are provided
by {\tt cpd\_rnd} in {\tt Tensorlab}.

\item \textbf{The Normal Form (NF) method  \cite{telen2021normal}}
(implemented by {\tt cpd\_hnf} \cite{telen2021normal} in {\tt Julia}).
We use the default setting of the code,
namely the {\tt \_eigs+newton} option in \cite{telen2021normal}.
This is a direct method that relates tensor decomposition problems to
solving polynomial systems using linear algebra operations.
For order-3 tensors with the rank $r \leq n_1$,
under Conjecture~1 of \cite{telen2021normal}, the NF method
can return a tensor decomposition if
$r \le (n_2-1) (n_3-1)$.
In computational practice, as mentioned in \cite{telen2021normal},
the NF method may solve tensor decomposition problems when
$r \leq n_1$ and $\frac{1}{2} n_2 n_3 < r < (n_2-1) (n_3-1) $.
A pair of positive integer parameters $(d,e)$ is used by the NF method.
When $(d,e)=(1,2)$ or $(2,1)$, the NF method can compute tensor decomposition
for generic rank-$r$ tensors with $r \leq \min\{n_1,n_2n_3/2\}$
under Conjecture~1 of \cite{telen2021normal}.

\item
\textbf{The Domanov and De Lathauwer’s algorithm (DDL)}\cite{domanov2017canonical}
(implemented by {\tt cpd3\_gevd} in the software {\tt Tensorlab}$^{+}$\cite{TensorlabPlus}).
This is also a direct method for computing tensor decompositions.
When the rank $r > n_2$, DDL needs an integer parameter $l \geq 0$
to construct an auxiliary matrix.
A larger $l$ could increase the size of the auxiliary matrix and hence,
increase the computational cost.
The DDL method can obtain tensor decompositions under certain conditions
as in \cite[Theorem~8]{domanov2017canonical}.
\end{itemize}

{For each case of $(n_1, n_2, n_3, r)$ in Table~\ref{Table:NF},
we generate $50$ instances of random real $\mF$ as in \reff{randF}.}
The average computational CPU time (in seconds) is reported in Table \ref{Table:NF}.
The GP, NF and DDL methods all get correct tensor decompositions.
{However, the NLS
success rate ranged from $0\%$ to $42\%$,
so, the performance of NLS is not reported in Table~\ref{Table:NF}.}

For the first two cases ($r=9,11$), the GP and NF methods
have similar performance, slightly faster than the DDL method.
For other cases ($r \ge 30$), {the GP method takes less time.}
The main cost of GP is to solve the $d_1$-by-$d_2$ linear system \eqref{eq: mAX},
where the matrix $\mathscr{A}(\mF)$ as in \eqref{eq: mAX}
is a block sparse matrix,
with $2\binom{n_3-1}{2}$ nonzero blocks.
The major cost of the NF method is to find the left nullspace
of ``$R_I(d,e)$" in \cite{telen2021normal}. 
When $(d,e)=(1,2)$, $R_I(d,e)$ has the size $\frac{n_2n_3(n_3+1)}{2} \times (n_2n_3-r)n_3$.
{Consider the case $(n_1,n_2,n_3)=(120,30,25)$ and $r=120$.
The GP method solves an $8280$-by-$2160$ sparse linear system.
Its coefficient matrix has approximately $8.3\%$ nonzero entries
and requires about $0.024$ GB of storage. For comparison, the NF
method computes the left null space of a $9750$-by-$15750$ matrix,
while the DDL method uses a $130500$-by-$7260$ auxiliary matrix.
Storing these two matrices in dense real double precision would
require approximately $1.23$ GB and $7.58$ GB, respectively.}
\begin{table}[!htp]
 \centering
 \caption{
Comparisons of GP, NF and DDL methods.
}
{\small
 \begin{tabular}{||l|c||r|r|r||}  \hline
 dimensions & rank & GP({\tt MATLAB}) &  NF({\tt Julia}) &  DDL({\tt MATLAB})  \\  \hline
$(n_1,n_2,n_3)$ & $r$  & CPU time & CPU time  & CPU time  \\ \hline
$(10,5,4)$        & $9$    &   $0.01$  &    $0.02$    &     $0.37$      \\ \hline
$(20,7,6)$        & $11$   &   $0.01$  &    $0.04$    &     $0.19$      \\ \hline
$(30,12,8)$       & $30$   &   $0.05$  &    $0.22$    &     $2.11$      \\ \hline
$(50,15,10)$      & $50$   &   $0.12$  &    $0.91$    &     $19.40$         \\ \hline
$(70,20,15)$      & $70$   &   $1.11$  &    $10.93$    &   $108.32$       \\ \hline
$(90,30,20)$      & $90$   &   $5.21$  &  $121.31$    &    $452.00$     \\\hline
$(120,30,25)$     & $120$  &   $10.60$  &  $412.32$    &  $2133.6$ \\ \hline 
\end{tabular}}
 \label{Table:NF}
 \par\smallskip
\end{table}
\end{example}

\begin{example}  \rm  \label{exm:GP:random}
We explore the performance of the GP method for computing rank decompositions
of randomly generated tensors. {When the rank $r \ll \frac{1}{2}n_2n_3$,
we propose a trick to reduce the computational cost.}
{For each case of $(n_1, n_2, n_3, r)$ in Table~\ref{tab:comptime},
we generate $20$ instances of random {complex} $\mF$ as in \reff{randF}.}

When the rank $r \ll \frac{1}{2}n_2n_3$,
it is unnecessary to solve the full linear system
\reff{eq: mAX} for all matrix variables $P_2, \ldots, P_{n_3}$.
Letting $n_3^{*} \coloneqq \lceil 2r/n_2 \rceil$,
we can randomly select a subset $S \subseteq \{1,\dots,n_3\}$
with the cardinality $|S| = n_3^{*}$.
Let $\mF^{*} \coloneqq \mF_{:,:,S}$ be the subtensor. Note that, in this case,
\[
3 \le n_3^{*} \ll n_3, \quad n_2 < r \le \lfloor n_2 n_3^{*}/2 \rfloor.
\]
So, $\mF^{*} \in \cpx^{n_1 \times n_2 \times n_3^{*}}$
is a tensor satisfying \reff{rel:n123:r}.
By Theorem~\ref{Prop:AFlid}, $\mathscr{A}(\mF^{*})$
has full column rank for the generic case.
Applying Algorithms~\ref{alg:order3} and \ref{alg:XP} to $\mF^{*}$,
we can get the decomposition
$\mF^{*}= U^{(1)} \circ U^{(2)} \circ \tilde{U}^{(3)}$,
where $\tilde{U}^{(3)}$ is the submatrix of $U^{(3)}$
whose rows are indexed by $S$. Each of the remaining rows of
$U^{(3)}$ can then be obtained by solving the least squares problem
(for each $k \in [n_3]\setminus S$)
\be \label{LS:n3-S}
\min_{w \in \cpx^r } \quad \lVert \mF_{:,:,k} - U^{(1)}\diag(w)(U^{(2)})^\top \rVert.
\ee
This technique can significantly reduce the size of the linear system
\reff{eq: mAX} when $n_3^* \ll n_3$,
and the ratio $n_3^*/n_3$ is approximately \(2r/(n_2n_3)\).
For example, for the last case in Table~\ref{tab:comptime},
it shrinks the size of the linear system from
$17820400$-by-$29900$ to $400$-by-$200$.

The computational performance of the GP method is reported in Table~\ref{tab:comptime}.
For each case of $(n_1, n_2, n_3,r)$, the average CPU time (in seconds) is reported
for the $20$ random instances of $\mF$. For every instance,
Algorithms~\ref{alg:order3} and \ref{alg:XP} successfully
returned a correct rank decomposition.
This shows that the GP method is efficient for
computing tensor decompositions of large scale tensors.
\begin{table}[htp]
\centering
\caption{Computational performance of the GP method
for computing tensor decompositions.}
\label{tab:comptime}
\begin{tabular}{||l|c|c|c|r||}
\hline
dimensions & upper bound  & rank & slices &  GP  \quad    \\ \hline
($n_1$,$n_2$,$n_3$)  & $ \min\{n_1, \lfloor \frac{n_2n_3}{2} \rfloor\}$ & $r$ & $n_3^{*}$ & $\text{CPU time}$  \\ \hline
$(100,50,50)$    &    $100$   &  $100$    & $4$  &   $1.26$  \\  \hline
$(200,150,100)$  &    $200$   &  $200$    & $3$  &   $4.11$  \\  \hline
$(400,250,200)$  &    $400$   &  $300$    & $3$  &  $25.11$  \\  \hline
$(500,300,200)$  &    $500$   &  $400$    & $3$  & $50.64$  \\  \hline
$(500,400,300)$  &    $500$   &  $500$    & $3$  & $110.02$  \\  \hline
\end{tabular}
\end{table}
\end{example}

\section{Conclusions}
\label{sc:con}

In this paper, we propose  a method for computing tensor decompositions
for cubic order tensors.
It is based on generating polynomials and generating matrices.
After the generating matrices are obtained,
a tensor decomposition can be obtained by solving some eigenvalue problems
and linear systems, which are standard routines in numerical linear algebra.
We focus on generic tensors in $\mathbb{C}^{n_1\times n_2 \times n_3}$
with dimensions $n_1\ge n_2 \ge n_3$ and the rank $r \le n_1$.
For the case $r\le n_2$, the generating matrices can be fully determined
by the equations of generating polynomials.
For the case $r > n_2$, we derive a set of quadratic equations
to determine the generating matrices. In particular, when
$r \le  \min \{n_1, \frac{1}{2} n_2n_3 \}$, we show that
the generating matrices can also be obtained
by solving a certain set of linear equations.
The numerical experiments demonstrate that
the GP method is efficient and effective
for computing cubic tensor decompositions
when the rank $r \le \min\{n_1, \frac{1}{2} n_2n_3 \}$.


\bigskip \noindent
{\bf Acknowledgements}
Jiawang Nie is partially supported by the NSF grant DMS-2513254
and the AFOSR grant FA9550-25-1-0298.
Hongchao Zhang and Zequn Zheng are partially supported by the NSF grants
DMS-2309545, DMS-2514001 and the ONR grant N00014-25-1-2520.
Zi Yang is partially supported by UAlbany-IBM CEAIS seed award and UAlbany start-up grant.

\bigskip \noindent
{\bf AI Disclosure}
AI was used to check the manuscript for grammatical and typographical errors.
Major contents of the paper, including mathematical analysis, proofs and computation,
were completed by the authors without AI assistance.


\end{document}